\documentclass[11pt]{article}

\usepackage[margin=1.15in]{geometry}
\usepackage{amsmath,amssymb,amsthm,mathtools}
\usepackage{enumitem}
\usepackage{xcolor}
\usepackage[colorlinks=true,linkcolor=blue,citecolor=blue,urlcolor=blue]{hyperref}
\usepackage[
  style=authoryear-comp,
  maxbibnames=99,
  mincitenames=1,
  maxcitenames=2,
  dashed=false,
  uniquename=false,
  uniquelist=false
]{biblatex}
\newtheorem{theorem}{Theorem}[section]
\newtheorem{lemma}[theorem]{Lemma}
\newtheorem{proposition}[theorem]{Proposition}
\newtheorem{corollary}[theorem]{Corollary}
\theoremstyle{definition}
\newtheorem{definition}[theorem]{Definition}
\newtheorem{assumption}[theorem]{Assumption}
\theoremstyle{remark}
\newtheorem{remark}[theorem]{Remark}

\newcommand{\pair}[2]{\langle #1, #2\rangle}

\numberwithin{equation}{section}
\begin{document}

\title{\bf Optimal dispatching of linear Hawkes processes}

\author{Shuren Wang\\
Rice University\\
\url{sw79@rice.edu}
\and
Guodong Pang\\
Rice University\\
\url{gdpang@rice.edu}}
\date{\today}

\maketitle

\begin{abstract}
We study optimal dispatching for a univariate linear Hawkes process with a general excitation kernel, using an age-measure formulation. An agent observes a self-exciting stream of events, receives a reward proportional to the accumulated event count at dispatch, and pays both a holding cost proportional to the accumulated count and a constant running cost. Future payoffs are discounted. The central device is an effective gain that reduces the terminal-reward stopping problem to the optimal harvesting of a running reward. Under mild regularity conditions, we establish a verification theorem and prove that the value function is the unique viscosity solution of the associated obstacle problem among continuous functions of at most linear growth. The uniqueness result rests on a comparison principle on the space of counting measures. When the excitation kernel is nonincreasing and each new event cannot increase the effective gain, we obtain an explicit optimal policy: dispatch as soon as the current event intensity reaches or falls below a cost-adjusted linear threshold in the accumulated count. Finally, we extend the analysis to repeated dispatching with a fixed setup cost. In the monotone regime, with zero setup cost, the optimal rate equals the instantaneous post-reset gain; it is attained by dispatching at the first arrival and approached by vanishingly short cycles. In the same regime, every positive setup cost admits an optimal positive-duration cycle and rules out optimizing sequences with vanishing discounted cycle durations. Moreover, the optimal rate is continuous as the setup cost tends to zero.
\end{abstract}

\section{Introduction}\label{sec:intro}
Events often cluster because their occurrence changes the immediate likelihood of future events. Linear Hawkes processes capture this feedback in a parsimonious way: each observed event adds a transient contribution to the intensity of subsequent arrivals. Since their introduction in \textcite{hawkes1971spectra}, they have been used to model financial order flow and market microstructure \parencite{bacry2014hawkes,bacry2015hawkes, hawkes2018hawkes}, 
seismic aftershocks \parencite{ogata1988statistical}, neural activity \parencite{johnson1996point}, the diffusion of information and content on social platforms \parencite{rizoiu2017hawkes}, and computer-network traffic \parencite{price2020nonparametric}. They also provide arrival models for service operations and queueing systems \parencite{daw2018queues,koops2018infinite,daw2025co,li2024heavy,li2026single,vuong2026time}. 

This paper studies dispatching decision problems associated with such an event stream. An agent accumulates events over time and chooses when to dispatch them, receiving a reward proportional to their accumulated number. Waiting increases the potential terminal reward because further events may arrive, but it also delays revenue, generates holding costs associated with the accumulated population, and requires continuing operating expenditure. 
The central question is therefore whether the current arrival momentum is sufficient to justify the cost of carrying the population already accumulated.

Our running motivation is \emph{launch timing}. Consider a firm preparing an initial public offering, releasing a new product, or concluding a marketing campaign. Registrations, pre-orders, subscriptions, and similar signals express customer interest. Each new signal may temporarily stimulate further interest, producing the self-excitation represented by a Hawkes intensity. At launch, the accumulated interest is converted into revenue. Delaying the launch allows the audience to grow, but potential customers have limited patience and the campaign requires continuing advertising expenditure. We model limited patience through a holding cost incurred per accumulated point per unit time, while advertising expenditure appears as a constant running cost. The agent's decision is when to stop marketing and launch. The same dispatching structure arises in transportation, logistics, and batch-service systems, where accumulated passengers, orders, or jobs are released by a vehicle or server; classical Poisson and stochastic-clearing formulations include \textcite{ross1969optimal} and \textcite{stidham1977cost}.  \textcite{wang2026optimal} study a related optimal batching problem with abandonment and characterize threshold policies under risk-neutral and risk-sensitive criteria.
 In comparison to these models, our formulation allows arrivals to be self-exciting and history-dependent.

Except in special cases such as the exponential kernel, the accumulated count and current intensity do not constitute a Markov state: the future intensity depends on the timing of all past events. We therefore formulate the problem using the \emph{age measure}, a counting measure recording the ages of all observed points. Between events, all ages increase deterministically; at each new event, an atom of age zero is added. This construction produces a piecewise deterministic Markov process on the space of counting measures and allows us to treat general excitation kernels.

The central structural observation is the gain identity \eqref{eq:gain-identity}, equivalently the reduction \eqref{eq:gain-reduction}. It separates the initial liquidation value from the incremental value of continuing and turns optimal dispatching into the optimal harvesting of the effective gain defined in \eqref{eq:gain}; this identity is the common starting point for dynamic programming, verification, and the explicit policies.

This representation yields both general and explicit results. At the general level, we establish the dynamic programming principle (Theorem~\ref{thm:dpp}), show that every state with strictly positive effective gain is a continuation state (Proposition~\ref{prop:positive-gain}), and prove a verification theorem for the associated obstacle problem (Theorem~\ref{thm:verification}). Under the stated kernel regularity conditions, the value function is continuous (Lemma~\ref{lem:V-regular}) and is the unique viscosity solution of this obstacle problem among continuous functions of at most linear growth (Theorem~\ref{thm:viscosity}). The main technical step is a comparison principle on the space of counting measures (Theorem~\ref{thm:comparison}). Its proof must address three features that are absent from standard finite-dimensional stopping problems: states can contain different numbers of atoms, ages range over an unbounded half-line, and each jump changes both the dimension of the state and the arrival intensity. Our argument combines a Lyapunov control of the population direction, compactification of the age coordinate, and a stratified doubling construction.

At the explicit level, we consider the regime where the effective gain is pathwise nonincreasing (Assumption~\ref{ass:monotone}), and obtain the affine threshold rule \eqref{eq:tau-star} and the explicit value \eqref{eq:explicit-value}: dispatch as soon as $\lambda(Z_t)\le\theta n(Z_t)+c_1/r$; see Theorem~\ref{thm:explicit-policy}. For exponential kernels, this becomes a two-dimensional count--intensity problem with an explicit jump-free hitting time and an almost surely finite optimal dispatch time (Corollary~\ref{cor:exponential-ray}).

The final part of the paper considers \emph{repeated dispatching}. At each dispatch, the agent collects the accumulated reward, pays a fixed setup cost, and resets the age measure to zero. We show that the infinite-horizon problem, even when history-dependent cycle rules are allowed, reduces to maximizing the expected discounted net reward per unit of expected discounted cycle time over a single cycle (Theorem~\ref{thm:repeated-reduction}). A parameterized family of auxiliary stopping problems then characterizes the optimal reward rate and identifies optimal cycles through a scalar root condition (Theorem~\ref{thm:repeated-root}). In the monotone regime, the setup cost can be absorbed into the running gain, yielding an auxiliary problem with a shifted gain and an explicit threshold policy (Proposition~\ref{prop:repeated-monotone-policy}). In this monotone regime, with zero setup cost, the optimal rate equals the instantaneous post-reset gain; it is attained by dispatching at the first arrival and is also approached by vanishingly short deterministic cycles. In the same regime, every positive setup cost admits an optimal positive-duration cycle and rules out optimizing sequences with vanishing discounted cycle durations. Moreover, the optimal rate is continuous as the setup cost tends to zero; reset friction therefore suppresses frequent clearing without creating a discontinuity in the limiting reward rate (Theorem~\ref{thm:monotone-repeated}).

\subsection{Literature review}
\paragraph{Hawkes processes and age-measure representations.}
Linear Hawkes processes were introduced in \textcite{hawkes1971spectra,hawkes1974cluster} as point processes whose conditional intensity depends linearly on their history. The general point-process background is presented in \textcite{daley2003introduction}; \textcite{bacry2014hawkes} develop a multivariate Hawkes model for high-frequency price and trade dynamics, while \textcite{lima2023hawkes} surveys modeling, inference, and control. For general excitation kernels, the accumulated count and current intensity need not form a Markov state. \textcite{boumezoued2016population} introduces an age-pyramid representation in which the population retains the relevant event history through the ages of its members. This population viewpoint underlies the age-measure state used here: ages evolve deterministically between events, and each new event adds an atom at age zero. The resulting piecewise-deterministic Markov formulation accommodates general kernels directly, without relying on the finite-dimensional representations available in special cases such as exponential excitation.

\paragraph{Optimal stopping for Poisson and related point-process models.}
Poisson embeddings and planar Poisson limits have been used to study optimal selection and best-choice problems; see \textcite{bruss1991embedding} and \textcite{gnedin2004best}. Using Poisson approximations of embedded planar point processes, \textcite{kuhne2000optimal} derive asymptotic stopping rules with discounting and observation costs, and \textcite{kuhne2004approximate} extend this approximation program to dependent sequences. A separate line of work concerns Bayesian quickest detection: \textcite{peskir2002solving} solve the Poisson disorder problem. These studies differ from ours in both objective and information structure. In particular, our affine stopping boundary in the monotone regime follows from pathwise monotonicity of the effective gain, not from a Poisson approximation or a posterior detection criterion. The payoff also depends on the accumulated population of a self-exciting event stream through both its terminal reward and its holding cost.
Classical dispatching and clearing models provide a closer operations background. \textcite{ross1969optimal} studies optimal dispatching of a Poisson process, with further treatment in \textcite{ross2013applied} and a train-dispatching example in \textcite{ross2014introduction}. \textcite{stidham1977cost} develops stochastic clearing systems and their fixed-clearing and holding-cost models, while \textcite{whitt1981stationary} characterizes the stationary distribution of a stochastic clearing process.

\paragraph{Control and stopping for Hawkes-driven systems.}
A substantial strand of the Hawkes control literature concerns influencing event intensities or steering a state process rather than stopping an autonomous event stream. \textcite{wang2017variational} develop variational feedback policies for systems driven by temporal point processes, and \textcite{lima2023hawkes} surveys this broader control literature. Dynamic pricing provides another important example of control in a self-exciting environment: \textcite{yuan2026dynamic} study finite-horizon pricing under a nonlinear self-exciting demand arrival process in which purchases stimulate future arrivals. 
Closer to the present decision problem, \textcite{agostino2026approximation} analyze a combined singular-control and optimal-stopping problem with Hawkes-driven dynamics and establish convergence of approximations based on rescaled Markov decision processes. In contrast, the agent in the present paper cannot influence arrivals: the only decision is when to stop and clear the accumulated population. The objective combines a terminal reward proportional to population size with discounted holding and operating costs, and the general-kernel formulation requires the age measure rather than a finite-dimensional controlled state.

\paragraph{Optimal stopping of PDMPs and measure-valued processes.}
The general theory of piecewise deterministic Markov processes (PDMPs) and their control is developed in \textcite{davis1993markov}; \textcite{costa1989impulse} study impulse control, and \textcite{gugerli1986optimal} analyzes optimal stopping for a finite-dimensional PDMP. Viscosity methods for PDMPs are treated by \textcite{davis1999piecewise}.

In terms of state space, the closest work is \textcite{cloez2020optimal}, who study random-horizon optimal stopping for measure-valued PDMPs motivated by population dynamics. They characterize value functions through iterations of a dynamic-programming operator and show that controlling the whole population cannot generally be reduced to controlling a randomly selected lineage. Our problem instead has an infinite discounted horizon, running holding and operating costs, a terminal reward proportional to population size, and Hawkes-dependent jump rates. General stochastic-control and integro-differential viscosity theory, as in \textcite{fleming2006controlled} and \textcite{barles2008second}, provides useful background but does not directly address a counting-measure state whose jumps change the number of atoms and whose ages are unbounded. These features require the dedicated comparison argument developed here; the explicit affine threshold in the monotone regime is likewise obtained from the specific effective-gain structure rather than from general PDMP theory.

\subsection{Organization of the paper}
Section~\ref{sec:hawkes} introduces the Hawkes age-measure process. Section~\ref{sec:problem} formulates the stopping problem and states the gain identity, dynamic programming principle, and verification, viscosity, and comparison results. Section~\ref{sec:monotone} derives the explicit threshold policy, and Section~\ref{sec:exponential} specializes it to exponential kernels. Section~\ref{sec:repeated} studies repeated dispatching and the short-cycle degeneration. Sections~\ref{app:problem-proofs} and~\ref{app:repeated-proofs} contain the proofs for Sections~\ref{sec:problem} and~\ref{sec:repeated}, and Section~\ref{sec:conclusion} concludes.

\subsection{Notation}\label{sec:notation}
$\mathcal{M}:=\mathcal{N}(\mathbb{R}_{+})$ denotes the space of finite counting measures on $\mathbb{R}_{+}$.  The null measure is denoted by $0$, and
\[
\mathcal{M}^{(N)}:=\{z\in\mathcal{M}:z(\mathbb{R}_{+})=N\},\qquad N\ge0,
\]
so that $\mathcal{M}=\bigsqcup_{N\ge0}\mathcal{M}^{(N)}$ and $\mathcal{M}^{(0)}=\{0\}$.  For $a \in \mathbb{R}_+$, $\delta_a$ is the Dirac measure at $a$. Every $z \in\mathcal{M}^{(N)}$ can therefore be written as
\[
z=\sum_{i=1}^N \delta_{a_{i}},
\]
where $(a_{i})$ is any enumeration of the atoms, including multiplicities.

For $N\ge1$ and $z,z'\in\mathcal{M}^{(N)}$, with respective age
enumerations $(a_i)_{i=1}^N$ and $(a_i')_{i=1}^N$, define
\[
d_N(z,z')
:=\min_{\sigma\in\mathfrak{S}_{N}}
\max_{1\le i\le N}|a_i-a'_{\sigma(i)}|,
\]
where $\mathfrak{S}_{N}$ denotes the set of permutations of
$\{1,\ldots,N\}$; we also set $d_0(0,0)=0$. The metric $d_N$ metrizes
convergence of unordered age vectors on $\mathcal{M}^{(N)}$.

For any $z\in \mathcal{M}$, let $\pair{f}{z}:=\int_{\mathbb{R}_{+}}f(a)\,z(da)$ and $n(z):=\pair{1}{z}$ for any measurable $f$ whose integral is well defined.  If $f$ is bounded and Borel measurable, then $z\mapsto\pair{f}{z}$ is Borel measurable; if $f$ is continuous, its restriction to each stratum is continuous.  For fixed $a\ge0$, the jump map $z\mapsto z+\delta_a$ is continuous from $\mathcal{M}^{(N)}$ into $\mathcal{M}^{(N+1)}$ and hence Borel measurable on $\mathcal{M}$.

We use the disjoint-union topology.  Thus $z_k\to z$ if and only if the measures $z_k$ eventually lie in the same stratum $\mathcal{M}^{(N)}$ as $z$ and their age vectors converge to those of $z$, up to permutation.  Equivalently, a set is open precisely when its intersection with every stratum is open.  In particular, $n$ is continuous and locally constant; this is not the vague topology, and convergence does not allow atoms to appear or disappear.  Unless stated otherwise, continuity, semicontinuity, and measurability on $\mathcal{M}$ refer to this topology and its Borel $\sigma$-algebra.  A function is continuous on $\mathcal{M}$ exactly when all its stratum restrictions are continuous, and a compact subset of $\mathcal{M}$ meets only finitely many strata and has bounded ages on each of them.  Finally, \emph{at most linear growth} means a bound of the form $|u(z)|\le \mathsf c(1+n(z))$ for some constant $\mathsf c$. Generic constants are denoted by $\mathsf c$ (possibly with subscripts) and may change from line to line; $C$ is reserved for the running cost.

\section{The Hawkes age-measure process}\label{sec:hawkes}
Let $(\Omega,\mathcal{F},(\mathcal{F}_{t})_{t\ge0},\mathbb{P})$ be a filtered probability space satisfying the usual conditions and carrying a Poisson random measure $\Pi(dt,d\xi)$ on $\mathbb{R}_{+}\times\mathbb{R}_{+}$ with intensity $dt\,d\xi$.

The linear Hawkes process $(N_t)$ has conditional intensity
\[
\lambda_{t}=\mu+\sum_{T_{i}<t}h(t-T_{i}), \quad t\ge 0,
\]
where $\{T_i\}$ is the sequence of event times.
In general, the process $(N_t,\lambda_t)_{t\ge0}$ need not be Markov because of its path-dependent structure.  For example, it is Markov for an exponential kernel $h(t)=\gamma e^{-\beta t}$ with $\gamma,\beta>0$.

We therefore use the age-measure representation of a linear Hawkes process, which yields a Markov representation. Suppose that pre-existing points have initial ages $a_j \ge 0$, encoded in the initial age measure $Z_0=z$, so that there are $n(z)$ points initially.
Then, at time $t \ge 0$, the age measure is
\[
Z_{t}=\sum_{j=1}^{n(z)} \delta_{a_j+t}+ \sum_{T_{i}\le t}\delta_{t-T_{i}}.
\]
The measure $Z_{t}$ is a counting measure on $\mathbb{R}_{+}$ recording the ages of all observed points. Define the \emph{aging flow} $A_{s}:\mathcal{M}\to\mathcal{M}$ by \[\pair{f}{A_{s}z}=\int f(a+s)\,z(da),\] i.e., all ages increase by $s$.
Equivalently, we can write $Z_t$ as
\begin{equation}\label{eq:hawkes-agemeasure}
Z_{t}=A_t z+ \sum_{T_{i}\le t}\delta_{t-T_{i}}.
\end{equation}

The linear Hawkes process driven by the initial measure $z\in \mathcal{M}$ can be represented as
\begin{equation}\label{eq:hawkes}
N_{t}^{z}:=\int_{0}^{t}\int_{\mathbb{R}_{+}}
\mathbf{1}_{\{\xi\le\lambda(Z_{s-})\}}\,\Pi(ds,d\xi),
\end{equation}
where the $(\mathcal{F}_{t})$-predictable intensity is $\lambda(Z_{s-})$ and
\begin{equation} \label{eq:lambdaZ}
\lambda(Z_{t})=\mu+\pair{h}{Z_{t}} = \mu+ \pair{h}{A_{t}z} +  \sum_{T_{i}\le t}h(t-T_{i})\,.
\end{equation}
The accumulated count satisfies $n(Z_t)=n(z)+N_{t}^{z}$ for each $t\ge 0$. For notational convenience, we often drop the dependence on the initial measure $z$ in $N_{t}^{z}$.

\begin{assumption}[Subcritical kernel]\label{ass:kernel}
The kernel $h:\mathbb{R}_{+}\to\mathbb{R}_{+}$ is measurable and bounded,
\begin{equation}\label{ass:kernel-sub}
\nu:=\|h\|_{L^{1}(\mathbb{R}_{+})}\in(0,1),
\qquad H:=\sup_{a\ge0}h(a)<\infty,
\end{equation}
and the baseline intensity satisfies $\mu>0$.
\end{assumption}

 Neither monotonicity nor differentiability of $h$ is needed for existence or for the moment estimates. Stronger regularity hypotheses are introduced only where they enter the arguments.

Under Assumption~\ref{ass:kernel}, equations \eqref{eq:hawkes-agemeasure} and \eqref{eq:hawkes} admit a unique pathwise nonexplosive solution, and $(Z_{t})$ is a Borel right process (a PDMP) on $\mathcal{M}$ with the strong Markov property \parencite[see][]{boumezoued2016population}.  We write $\mathbb{P}_{z}$ and $\mathbb{E}_{z}$ for the law and expectation given $Z_{0}=z$.  Boundedness of $h$ also gives the frequently used bound
\begin{equation}\label{eq:intensity-linear-bound}
\lambda(z)\le \mu+Hn(z).
\end{equation}

\subsection{Pathwise identity and generator}
For every $f\in C^{1}(\mathbb{R}_{+})$ with $f'\in L^{\infty}$, one has the pathwise identity
\begin{equation}\label{eq:pathwise}
\pair{f}{Z_{t}}
=\pair{f}{Z_{0}}+\int_{0}^{t}\pair{f'}{Z_{s}}\,ds
+\int_{0}^{t}f(0)\,dN_{s}.
\end{equation}
Indeed,
\[
\langle f,Z_t\rangle
=\int_{\mathbb{R}_+}f(a)\,Z_t(da)
=\sum_{j=1}^{n(z)}f(a_j+t)+\sum_{T_i\le t}f(t-T_i).
\]
For each initial point $j=1,\dots,n(z)$,
\[
f(a_j+t)=f(a_j)+\int_0^t f'(a_j+s)\,ds,
\]
and hence
\[
\pair{f}{A_t z}=\pair{f}{Z_0}+\int_0^t\pair{f'}{A_s z}\,ds.
\]
For each new point $T_i\in(0,t]$,
\[
f(t-T_i)=f(0)+\int_{T_i}^t f'(s-T_i)\,ds.
\]
Consequently,
\begin{align*}
\sum_{T_i\le t}f(t-T_i)
&=\sum_{T_i\le t}f(0)
+\int_0^t\Big(\sum_{T_i\le s}f'(s-T_i)\Big)\,ds\\
&=\int_0^t f(0)\,dN_s
+\int_0^t\Big\langle f',\sum_{T_i\le s}\delta_{s-T_i}\Big\rangle\,ds.
\end{align*}
Combining these terms yields \eqref{eq:pathwise}.
The first integral represents continuous aging between jumps, and the second represents the discrete jumps due to new arrivals.

For the flow-differential formulation, we impose the following additional regularity condition. Unless otherwise stated, it remains in force for the rest of the paper; in particular, it provides the continuity used in the proof of Proposition~\ref{prop:positive-gain}. The existence and moment results, and the gain identity below, remain valid under Assumption~\ref{ass:kernel} alone.
\begin{assumption}[Flow regularity]\label{ass:kernel-c1}
The kernel $h$ belongs to $C^{1}(\mathbb{R}_{+})$ and $\|h'\|_{\infty}<\infty$.  Together with integrability and nonnegativity, this implies $h(a)\to0$ as $a\to\infty$.
\end{assumption}

For the initial atoms, the intensity along the aging flow is
\[
\lambda(A_s z) = \mu + \langle h, A_s z \rangle = \mu + \int_{\mathbb{R}_+} h(a + s)\,z(da) = \mu + \sum_{i=1}^{n(z)} h(a_i + s).
\]
Hence, the aging drift of this intensity is
\begin{equation}\label{eq:kappa}
\frac{d}{ds}\lambda(A_{s}z)\Big|_{s=0} = \int_{\mathbb{R}_+} h'(a) z(da) =-\kappa(z), \quad \text{where} \quad \kappa(z):=-\pair{h'}{z}.
\end{equation}
The minus sign in $\kappa(z)$ ensures that $\kappa(z)\ge0$ whenever the excitation kernel $h$ is nonincreasing.

The extended generator of $(Z_{t})$ acts on cylindrical functions
\begin{equation}\label{eq:cylindrical}
\varphi(z)=\psi\big(\pair{f_{1}}{z},\dots,\pair{f_{k}}{z}\big),
\qquad
\psi\in C^{1}(\mathbb{R}^{k})\ \text{with $\psi,\nabla\psi$ of at most polynomial
growth},
\end{equation}
with $f_{i}\in\{1\}\cup\{f\in C^{1}(\mathbb{R}_{+}): f,f'\ \text{bounded}\}$ for each $i$, by
\begin{equation}\label{eq:generator}
\mathcal{L}\varphi(z)
=D\varphi(z)+\lambda(z)\big[\varphi(z+\delta_{0})-\varphi(z)\big],
\end{equation}
where $D\varphi$ is the flow (aging) derivative
\begin{equation}\label{eq:flowder}
D\varphi(z)
:=\frac{d}{ds}\varphi(A_{s}z)\Big|_{s=0}
=\sum_{i=1}^{k}\partial_{i}\psi\big(\pair{f_{1}}{z},\dots,\pair{f_{k}}{z}\big)
\pair{f_{i}'}{z}.
\end{equation}
The class \eqref{eq:cylindrical} contains the functional $n(z)=\pair{1}{z}$ (with $D n=0$ and $n(z+\delta_{0})-n(z)=1$) and, under Assumption~\ref{ass:kernel-c1}, $\lambda(z)=\mu+\pair{h}{z}$ (with $D\lambda=-\kappa$ and jump increment $h(0)$).

We have the decomposition
\begin{align*}
\varphi(Z_t) &= \varphi(Z_0) + \int_0^t D\varphi(Z_s)\,ds + \int_0^t [\varphi(Z_{s-} + \delta_0) - \varphi(Z_{s-})]\,dN_s \\
&= \varphi(Z_0) + \int_0^t \mathcal{L}\varphi(Z_s)\,ds+ \int_0^t [\varphi(Z_{s-} + \delta_0) - \varphi(Z_{s-})]\,dM_s,
\end{align*}
where $M_t = N_t - \int_0^t \lambda(Z_{s-})\,ds$ is a local martingale.

The Dynkin formula
\begin{equation}\label{eq:dynkin}
\mathbb{E}_{z}\varphi(Z_{\tau})
=\varphi(z)+\mathbb{E}_{z}\int_{0}^{\tau}\mathcal{L}\varphi(Z_{s})\,ds
\end{equation}
holds for bounded stopping times $\tau$ by localization and the finite-horizon polynomial moments in Lemma~\ref{lem:moments}.  For unbounded $\tau$, we use \eqref{eq:dynkin} only after localization, under the corresponding terminal and integrated-moment conditions; for the linear and discounted applications below, these follow from Lemma~\ref{lem:moments}.  This qualification is needed because polynomial growth of $\varphi$ alone does not justify an unbounded-time Dynkin formula.

\section{The optimal stopping problem}\label{sec:problem}

We formulate the optimal stopping problem associated with the age-measure process $(Z_t)$.
Define the terminal reward by $R(z):=r\,n(z)$ and the running cost by
\begin{equation}\label{eq:running-cost}
C(z):=c_{0}\,n(z)+c_{1}.
\end{equation}
The running cost comprises a holding (patience) cost proportional to the accumulated population size and a constant running-cost rate, such as advertising expenditure per unit time.

\begin{assumption}[Payoff parameters]\label{ass:payoff}
The reward, cost, and discount parameters satisfy $r>0$, $c_{0}>0$, $c_{1}\ge0$, and $\rho>0$.
\end{assumption}

The case $c_{1}=0$ is the pure holding-cost model; the interpretations below assume $c_{1}>0$, but no result requires it.

Let $\mathcal{T}$ denote the set of $(\mathcal{F}_{t})$-stopping times.  The objective and the value function are
\begin{equation}\label{eq:objective}
\begin{aligned}
J(z,\tau) & :=\mathbb{E}_{z}\Big[e^{-\rho\tau}R(Z_{\tau}) -\int_{0}^{\tau}e^{-\rho t}C(Z_{t})\,dt\Big], \\
 V(z)&:=\sup_{\tau\in\mathcal{T}}J(z,\tau),
\end{aligned}
\end{equation}
with the convention $e^{-\rho\infty}=0$.  By Lemma~\ref{lem:moments} below, the expectations are well defined and $V$ has at most linear growth: $R(z)\le V(z)\le \mathsf c_{r,\rho,\mu,\nu}(1+n(z))$.

\begin{definition}[Effective gain]\label{def:effective-gain}
The \emph{effective gain} is
\begin{equation}\label{eq:gain}
G(z):=r\lambda(z)-(\rho r+c_{0})\,n(z)-c_{1},
\qquad z\in\mathcal{M}.
\end{equation}
We write $\theta:=\rho+c_{0}/r$, so that $\{G>0\}=\{\lambda>\theta n+c_{1}/r\}$ and $\{G\le0\}=\{\lambda\le\theta n+c_{1}/r\}$.  The line $\{\lambda=\theta n+c_{1}/r\}$ is called the \emph{threshold line}; it is the ray $\{\lambda=\theta n\}$ shifted up by the normalized constant running-cost (advertising) rate $c_{1}/r$.
\end{definition}

\begin{lemma}[Gain identity]\label{lem:gain-identity}
For every $z\in\mathcal{M}$ and $\tau\in\mathcal{T}$,
\begin{equation}\label{eq:gain-identity}
J(z,\tau)=R(z)+\mathbb{E}_{z}\int_{0}^{\tau}e^{-\rho t}G(Z_{t})\,dt,
\end{equation}
and consequently,
\begin{equation}\label{eq:gain-reduction}
W(z):=V(z)-R(z) =\sup_{\tau\in\mathcal{T}}\mathbb{E}_{z}\int_{0}^{\tau}e^{-\rho t}G(Z_{t})\,dt.
\end{equation}
\end{lemma}

The identity follows from the integration-by-parts formula for $e^{-\rho t}R(Z_{t})$ and the compensation of the jump term.  The reduction \eqref{eq:gain-reduction} is the basis of the whole analysis: optimal stopping is equivalent to choosing when to stop harvesting the
running reward $G$.

\begin{theorem}[Dynamic programming principle]\label{thm:dpp}
For every $z\in\mathcal{M}$ and every $\sigma\in\mathcal{T}$,
\begin{equation}
V(z) =\sup_{\tau\in\mathcal{T}}
\mathbb{E}_{z}\Big[e^{-\rho(\tau\wedge\sigma)}R(Z_{\tau\wedge\sigma}) -\int_{0}^{\tau\wedge\sigma}e^{-\rho t}C(Z_{t})\,dt
+e^{-\rho\sigma}\big(V(Z_{\sigma})-R(Z_{\sigma})\big)
\mathbf{1}_{\{\tau>\sigma\}}\Big],
\label{eq:dpp}
\end{equation}
and equivalently,
\begin{equation}\label{eq:dpp-W}
W(z)=\sup_{\tau\in\mathcal{T}}\mathbb{E}_{z}\Big[ \int_{0}^{\tau\wedge\sigma}e^{-\rho t}G(Z_{t})\,dt +e^{-\rho\sigma}W(Z_{\sigma})\mathbf{1}_{\{\tau>\sigma\}}\Big].
\end{equation}
\end{theorem}

The proof, by the strong Markov property and measurable selection, is standard and is recalled in Section~\ref{app:dpp}.

\begin{proposition}\label{prop:positive-gain}
Under Assumptions~\ref{ass:kernel} and~\ref{ass:kernel-c1}, if $G(z)>0$, then $W(z)>0$, i.e., $z$ is a continuation point: $\{G>0\}\subseteq\mathcal{C}:=\{V>R\}$.  In particular, the stopping region $\mathcal{S}:=\{V=R\}$ satisfies $\mathcal{S}\subseteq\{G\le0\}$.
\end{proposition}

\subsection{Verification theorem}

The Hamilton--Jacobi--Bellman variational inequality associated with \eqref{eq:objective} is the obstacle problem for the value function $v(z)$:
\begin{equation}\label{eq:hjb}
\min\{v(z)-R(z),\ \rho v(z)-\mathcal{L} v(z)+C(z)\}=0, \qquad z\in\mathcal{M},
\end{equation}
with $\mathcal{L}$ given by \eqref{eq:generator}.  Because the state space is a space of counting measures, we use the following viscosity notion.  It is in the classical spirit of \textcite{fleming2006controlled}, adapted to the PDMP setting of \textcite{davis1999piecewise} and to nonlocal operators following \textcite{barles2008second}.

\begin{definition}\label{def:viscosity}
A locally bounded upper (resp.\ lower) semicontinuous function $u$ on $\mathcal{M}$ is a \emph{viscosity subsolution} (resp.\ \emph{supersolution}) of \eqref{eq:hjb} if, for every cylindrical test function $\varphi$ of the form \eqref{eq:cylindrical} and every $z^{*}$ at which $u-\varphi$ attains a global maximum (resp.\ minimum) with $u(z^{*})=\varphi(z^{*})$,
\[
\min\{u(z^{*})-R(z^{*}),\
\rho u(z^{*})-D\varphi(z^{*})
-\lambda(z^{*})\big[u(z^{*}+\delta_{0})-u(z^{*})\big]
+C(z^{*})\}\le0\ \ (\text{resp.}\ \ge0).
\]
A \emph{viscosity solution} $u$ is a continuous function that is both a viscosity subsolution and a viscosity supersolution.
\end{definition}

Recall that the generator $\mathcal{L}$ in \eqref{eq:generator} contains the aging directional derivative. In Definition~\ref{def:viscosity}, this derivative is evaluated using the well-defined flow derivative $D\varphi(z^*)$ of a smooth cylindrical test function $\varphi$ that touches $u$ at $z^*$ from above or below. The jump operator $\big[u(z^{*}+\delta_{0})-u(z^{*})\big]$, however, is evaluated using $u$ itself, consistent with standard nonlocal viscosity theory.

\begin{theorem}[Verification]\label{thm:verification}
Let $v:\mathcal{M}\to\mathbb{R}_{+}$ be continuous, of at most linear growth $|v(z)|\le \mathsf c(1+n(z))$, and flow-differentiable along $s\mapsto A_{s}z$, with
\begin{equation}\label{eq:verification-regularity}
t\longmapsto D v(Z_{t})\quad\text{locally bounded and right-continuous.}
\end{equation}
Suppose also that $v$ solves \eqref{eq:hjb} pointwise: $v\ge R$, $\rho v-\mathcal{L} v+C\ge0$, and $(v-R)(\rho v-\mathcal{L} v+C)=0$ on $\mathcal{M}$.  Then $v=V$, and $\tau^{*}:=\inf\{t\ge0:\ v(Z_{t})=R(Z_{t})\}$ is optimal.
\end{theorem}

The proof (Dynkin's formula applied to $e^{-\rho t}v(Z_{t})$ on the continuation region) is given in Section~\ref{app:verification}. Condition \eqref{eq:verification-regularity} is the natural PDMP regularity condition.

\subsection{The value function as the unique viscosity solution}
The results of this subsection establish well-posedness.

\begin{lemma}[Regularity of $V$]\label{lem:V-regular}
The value function $V$ in \eqref{eq:objective} is continuous on $\mathcal{M}$ and has at most linear growth. More precisely, for each fixed $N$ there is a modulus $\omega_{N}$, with $\omega_{N}(s)\downarrow0$ as $s\downarrow0$, such that
\begin{equation}\label{eq:V-modulus}
|V(z)-V(z')|\le \omega_{N}\big(d_{N}(z,z')\big), \qquad z,z'\in\mathcal{M}^{(N)},
\end{equation}
where $d_{N}$ is the metric on $\mathcal{M}^{(N)}$ defined in Section~\ref{sec:notation}.
As a consequence, $W$ is also continuous on $\mathcal{M}$ and has at most linear growth.
\end{lemma}

The proof uses a branching-cluster coupling argument: if two initial age measures $z$ and $z'$ have very similar ages ($a_i \approx a_i'$), then we can couple the future arrivals induced by $z$ and $z'$ on the same probability space so that, with very high probability, the two processes generate the same future arrival times. See Section~\ref{app:continuity} for the proof.

\begin{theorem}\label{thm:viscosity}
The value function $V$ in \eqref{eq:objective} is the unique viscosity solution of \eqref{eq:hjb}, in the sense of Definition~\ref{def:viscosity}, among continuous functions with at most linear growth.
\end{theorem}

The uniqueness assertion relies on the following comparison principle for viscosity solutions.

\begin{theorem}[Comparison principle]\label{thm:comparison}
Let $u$ (resp.\ $w$) be a viscosity subsolution (resp.\ supersolution) of \eqref{eq:hjb} with at most linear growth, $|u(z)|+|w(z)|\le \mathsf c(1+n(z))$.  Then $u\le w$ on $\mathcal{M}$.
\end{theorem}

\section{Explicit threshold policy for a nonincreasing kernel}\label{sec:monotone}

\begin{assumption}[Monotone regime]\label{ass:monotone}
The kernel $h$ is nonincreasing on $\mathbb{R}_{+}$ and
\begin{equation}\label{eq:monotone-condition}
r\,h(0)\le \rho r+c_{0}
\qquad\Big(\text{equivalently } h(0)\le\theta\Big).
\end{equation}
\end{assumption}

 Between jumps, aging cannot increase the intensity contribution of any existing point, while the accumulated count remains constant. At a jump, the displayed condition ensures that the additional excitation cannot outweigh the increment in discounting and holding costs. The effective gain is therefore pathwise nonincreasing. Importantly, this does not require the intensity itself to be nonincreasing: new events may still produce upward jumps in intensity, but they cannot increase the net advantage of waiting.

The next lemma is the pathwise heart of the explicit solution.

\begin{lemma}[Pathwise monotonicity of the gain]\label{lem:gain-monotone}
Under Assumption~\ref{ass:monotone}, for every $z\in\mathcal{M}$ the process $t\mapsto G(Z_{t})$ is nonincreasing $\mathbb{P}_{z}$-a.s.  In particular, the sublevel set $\{G\le0\}$ is pathwise absorbing: once $G(Z_{t})\le0$, one has $G(Z_{s})\le0$ for all $s\ge t$.
\end{lemma}

\begin{proof}
Between jumps, $Z_{t}=A_{t-s}Z_{s}$ and $\lambda(A_{u}z)=\mu+\pair{h(u+\cdot)}{z}$ is nonincreasing in $u$ since $h$ is nonincreasing, while $n$ is constant; hence $G$ is nonincreasing.  At a jump time $T_{i}$,
\[
\begin{aligned}
G(Z_{T_{i}})-G(Z_{T_{i}-})
&=r\big(\lambda(Z_{T_{i}-})+h(0)\big)-(\rho r+c_{0})(n+1)-c_{1}\\
&\quad-\big(r\lambda(Z_{T_{i}-})-(\rho r+c_{0})n-c_{1}\big)\\
&=rh(0)-(\rho r+c_{0})\le0
\end{aligned}
\]
by the condition in \eqref{eq:monotone-condition}. Hence the claims hold.
\end{proof}

\begin{theorem}[Explicit optimal policy]\label{thm:explicit-policy}
Under Assumptions~\ref{ass:kernel}, \ref{ass:kernel-c1}, \ref{ass:payoff}, and~\ref{ass:monotone}, the threshold stopping time
\begin{equation}\label{eq:tau-star}
\tau^{*}:=\inf\{t\ge0:\ G(Z_{t})\le0\} =\inf\{t\ge0:\ \lambda(Z_{t})\le\theta\,n(Z_{t})+c_{1}/r\}
\end{equation}
is optimal for \eqref{eq:objective}, and
the value function is given explicitly by
\begin{equation}\label{eq:explicit-value}
V(z)=R(z)+\mathbb{E}_{z}\int_{0}^{\tau^{*}}e^{-\rho t}G(Z_{t})\,dt.
\end{equation}
The stopping region is exactly the closed set $\mathcal{S}=\{G\le0\}=\{\lambda\le\theta n+c_{1}/r\}$. Thus, the optimal stopping boundary is the straight line $\lambda=\theta n+c_{1}/r$ in the $(n,\lambda)$-plane.
\end{theorem}

\begin{proof}
By Lemma~\ref{lem:gain-monotone}, $t\mapsto G(Z_{t})$ is nonincreasing a.s.  Hence for every $\tau\in\mathcal{T}$, writing $G_{t}:=G(Z_{t})$,
\[
\int_{0}^{\tau}e^{-\rho t}G_{t}\,dt
\le \int_{0}^{\tau\wedge\tau^{*}}e^{-\rho t}G_{t}\,dt
\le \int_{0}^{\tau^{*}}e^{-\rho t}G_{t}\,dt
\qquad\text{a.s.},
\]
because $G_{t}>0$ on $[0,\tau^{*})$ and $G_{t}\le0$ on $(\tau^{*},\infty)$.  Taking expectations and using the gain identity \eqref{eq:gain-identity} yields $J(z,\tau)\le J(z,\tau^{*})$, and \eqref{eq:explicit-value} is \eqref{eq:gain-reduction} evaluated at $\tau^{*}$.  The identification of $\mathcal{S}$ follows from Proposition~\ref{prop:positive-gain} and the absorption.
\end{proof}

\begin{corollary}[Explicit solution of the obstacle problem]\label{cor:explicit-hjb}
The function $V$ of \eqref{eq:explicit-value} is continuous and is a viscosity solution of \eqref{eq:hjb}.  The threshold stopping time $\tau^{*}$ in \eqref{eq:tau-star} is optimal, $V=R$ on the stopping region $\{\lambda\le\theta n+c_{1}/r\}$, and value matching $V=R$ holds on the threshold line $\{\lambda=\theta n+c_{1}/r\}$.
\end{corollary}

\begin{proof}
Immediate from Theorems~\ref{thm:viscosity} and~\ref{thm:explicit-policy}.
\end{proof}

\subsection{Exponential kernels}\label{sec:exponential}

Let $h(a)=\gamma e^{-\beta a}$ with $\gamma>0$, $\beta>0$, and $\nu=\gamma/\beta<1$.  Then $\kappa(z)=\beta\pair{h}{z}=\beta(\lambda(z)-\mu)$, so the pair $(N_{t},\lambda_{t})$ is a two-dimensional Markov process:
\begin{equation}\label{eq:exp-dynamics}
d\lambda_{t}=-\beta(\lambda_{t}-\mu)\,dt+\gamma\,dN_{t},
\qquad
\lambda_{0}=\lambda(z),
\end{equation}
and by the Markov property and the DPP the value function can be written as $V(z)=\mathsf V(n(z),\lambda(z))$, where $\mathsf V$ is the value function of the stopping problem for \eqref{eq:exp-dynamics}.  The generator acts on
$\varphi(n,\lambda)$ by
\begin{equation}\label{eq:exp-generator}
\mathcal{L}\varphi(n,\lambda)
=-\beta(\lambda-\mu)\,\partial_{\lambda}\varphi(n,\lambda)
+\lambda\big[\varphi(n+1,\lambda+\gamma)-\varphi(n,\lambda)\big].
\end{equation}

\begin{corollary}[Monotone regime: threshold-line boundary]\label{cor:exponential-ray}
If $\gamma\le\theta$, the optimal stopping region is $\mathcal{S}=\{(n,\lambda):\lambda\le\theta n+c_{1}/r\}$, and, from $(n,\lambda)$ with $\lambda>\theta n+c_{1}/r$, the jump-free hitting time of the threshold line is
\begin{equation}\label{eq:t0}
t_{0}(n,\lambda) =\frac1\beta\log\frac{\lambda-\mu}{\theta n+c_{1}/r-\mu} \qquad(\theta n+c_{1}/r>\mu),
\end{equation}
with the convention $t_{0}=+\infty$ if $\theta n+c_{1}/r\le\mu$.  The optimal stopping time $\tau^{*}$ is almost surely finite, and $\mathsf V(n,\lambda)>rn$ on $\{\lambda>\theta n+c_{1}/r\}$.
\end{corollary}

\begin{proof}
Between jumps, \eqref{eq:exp-dynamics} gives $\lambda_t-\mu=(\lambda-\mu)e^{-\beta t}$; equating this expression to $\theta n+c_{1}/r-\mu$ yields \eqref{eq:t0}. If $\theta n+c_{1}/r\le\mu$, the jump-free flow has the equilibrium $\lambda=\mu\ge\theta n+c_{1}/r$ and never reaches the line. Jumps nevertheless occur at rate $\lambda\ge\mu>0$, each raising $\theta n+c_{1}/r$ by $\theta$ while raising $\lambda$ by only $\gamma\le\theta$. The gap $\lambda_t-\theta N_t-c_{1}/r$ is therefore nonincreasing, and after finitely many jumps one has $\theta N_t+c_{1}/r>\mu$. From then on the residual flow time \eqref{eq:t0} decreases at unit speed between jumps and drops further at each jump, so the line is reached in finite time. Hence $\tau^{*}<\infty$ a.s. Finally, $G=r(\lambda-\theta n-c_{1}/r)>0$ on $\{\lambda>\theta n+c_{1}/r\}$, so Proposition~\ref{prop:positive-gain} gives $\mathsf V(n,\lambda)>rn$ there.
\end{proof}

\section{Repeated dispatching}\label{sec:repeated}
We now allow the agent to clear the accumulated points repeatedly.  At a dispatch occurring at local cycle time $\tau$, the agent collects the terminal reward, pays the running costs incurred during the cycle and a fixed setup cost $\alpha \ge 0$, and resets the age measure instantaneously to zero.  Thus every cycle starts with $Z_0=0$ and has the same law as the one-cycle problem.  Throughout this section, $\alpha$ denotes the fixed setup cost.  In particular,
\begin{equation}\label{eq:reset-gain-zero}
R(0)=0,\qquad \lambda(0)=\mu,\qquad G(0)=r\mu-c_1.
\end{equation}

\subsection{Cycle objective and infinite-horizon value}
For a cycle stopping time $\tau$, define its expected discounted duration and expected terminal discount factor by
\begin{equation}\label{eq:discounted-average}
D_{\rho}(\tau):=\mathbb E_0\int_0^\tau e^{-\rho t}\,dt
=\frac{1-q_\rho(\tau)}{\rho},
\qquad
q_\rho(\tau):=\mathbb E_0[e^{-\rho\tau}].
\end{equation}
Because the fixed cost is paid at clearing, the net one-cycle payoff is
\begin{equation}\label{eq:cycle-payoff-fixed}
J_\alpha(0,\tau)
:=J(0,\tau)-\alpha q_\rho(\tau)
=\mathbb E_0\!\left[
e^{-\rho\tau}\bigl(R(Z_\tau)-\alpha\bigr)
-\int_0^\tau e^{-\rho t}C(Z_t)\,dt\right].
\end{equation}
The gain identity with $Z_0=0$ therefore gives
\begin{equation}\label{eq:cycle-gain}
J_\alpha(0,\tau)
=\mathbb E_0\int_0^\tau e^{-\rho t}G(Z_t)\,dt
-\alpha q_\rho(\tau),
\end{equation}
where, starting from the reset state,
\[
G(Z_t)=r\mu-c_1+
\sum_{T_i\le t}\bigl(rh(t-T_i)-(\rho r+c_0)\bigr).
\]
Whenever $D_\rho(\tau)>0$, define the discounted-average net reward and the optimal reward rate by
\begin{equation}\label{eq:cycle-average}
\overline J_{\rho,\alpha}(\tau)
:=\frac{J_\alpha(0,\tau)}{D_\rho(\tau)},
\qquad
\eta_{\rho,\alpha}^*
:=\sup_{\tau:D_\rho(\tau)>0}\overline J_{\rho,\alpha}(\tau).
\end{equation}

To see why \eqref{eq:cycle-average} is the relevant infinite-horizon criterion, consider first a fixed cycle rule $\tau$ with $D_\rho(\tau)>0$, repeated independently after every reset.  If $S_0=0$ and $S_k$ is the $k$th clearing time, then $\mathbb E[e^{-\rho S_k}]=q_\rho(\tau)^k$.  Consequently, the total expected discounted net reward is
\begin{equation}\label{eq:stationary-cycle-value}
U_{\rho,\alpha}(\tau)
:=\sum_{k=0}^{\infty}q_\rho(\tau)^kJ_\alpha(0,\tau)
=\frac{J_\alpha(0,\tau)}{1-q_\rho(\tau)}
=\frac{\overline J_{\rho,\alpha}(\tau)}{\rho}.
\end{equation}
The series converges because $D_\rho(\tau)>0$ implies $q_\rho(\tau)<1$.

More generally, let $\mathfrak P$ be a history-dependent sequence of cycle rules with strictly positive discounted cycle durations and clearing times $S_k\uparrow\infty$.  Its value is
\begin{equation}\label{eq:history-policy-value}
U_{\rho,\alpha}(\mathfrak P)
=\mathbb E\!\left[\sum_{k=1}^{\infty}
e^{-\rho S_{k-1}}J_k\right],
\end{equation}
where $J_k$ is the conditional expected net payoff of the $k$th cycle, discounted to its start time $S_{k-1}$ and including its fixed setup cost.

\begin{theorem}[Reduction to one cycle]\label{thm:repeated-reduction}
The infinite-horizon repeated-dispatching value satisfies
\begin{equation}\label{eq:repeated-value}
\sup_{\mathfrak P}U_{\rho,\alpha}(\mathfrak P)
=\frac{\eta_{\rho,\alpha}^*}{\rho}
=\sup_{\tau:D_\rho(\tau)>0}
\frac{J_\alpha(0,\tau)}{1-q_\rho(\tau)}.
\end{equation}
Moreover, independent repetition of a fixed cycle rule attains the infinite-horizon supremum whenever that rule attains $\eta_{\rho,\alpha}^*$.  Equivalently, the stationary value $U_{\rho,\alpha}^*=\eta_{\rho,\alpha}^*/\rho$ satisfies the reset Bellman equation
\begin{equation}\label{eq:reset-bellman}
U_{\rho,\alpha}^*
=\sup_{\tau:D_\rho(\tau)>0}
\left\{J(0,\tau)-\alpha q_\rho(\tau)
+q_\rho(\tau)U_{\rho,\alpha}^*\right\}.
\end{equation}
\end{theorem}

The proof is given in Section~\ref{app:repeated-reduction}.

\subsection{Average-reward parameterization}
For $\eta\in\mathbb R$, define the fixed-cost auxiliary stopping value
\begin{align}
A_{\rho,\alpha}(\eta)
&:=\sup_{\tau\in\mathcal T}
\left\{J_\alpha(0,\tau)-\eta D_\rho(\tau)\right\}\notag\\
&=\sup_{\tau\in\mathcal T}\mathbb E_0\!\left[
\int_0^\tau e^{-\rho t}\bigl(G(Z_t)-\eta\bigr)\,dt
-\alpha e^{-\rho\tau}\right].
\label{eq:discounted-average-penalty}
\end{align}
We include a zero-valued no-dispatch option in the parameterized problem and set
\begin{equation}\label{eq:auxiliary-cycle-form}
\Phi_{\rho,\alpha}(\eta):=A_{\rho,\alpha}(\eta)\vee0.
\end{equation}
This option is used only to formulate the scalar root condition; it does not add a zero-duration cycle to the repeated-dispatching problem.  When $\alpha=0$, stopping immediately already gives value zero, so $\Phi_{\rho,0}=A_{\rho,0}$ and \eqref{eq:auxiliary-cycle-form} reduces to the zero-setup-cost formulation.  The scalar $\eta$ may be interpreted as an opportunity cost per unit time, and the construction is the fixed-cost version of Dinkelbach's fractional-programming method \parencite{dinkelbach1967nonlinear}.

\begin{theorem}[Root characterization and optimal cycles]\label{thm:repeated-root}
The function $\Phi_{\rho,\alpha}$ is convex, nonincreasing, and $1/\rho$-Lipschitz.  Its sign characterizes $\eta_{\rho,\alpha}^*$:
\begin{equation}\label{eq:root-sign}
\Phi_{\rho,\alpha}(\eta)>0
\quad\Longleftrightarrow\quad
\eta<\eta_{\rho,\alpha}^*,
\qquad
\Phi_{\rho,\alpha}(\eta)=0
\quad\Longleftrightarrow\quad
\eta\ge\eta_{\rho,\alpha}^*.
\end{equation}
In particular,
\begin{equation}\label{eq:root-characterization}
\eta_{\rho,\alpha}^*
=\inf\{\eta\in\mathbb R:\Phi_{\rho,\alpha}(\eta)=0\}.
\end{equation}
Furthermore, a cycle rule $\tau^\sharp$ with $D_\rho(\tau^\sharp)>0$ is optimal for repeated dispatching if and only if it attains the supremum in $A_{\rho,\alpha}(\eta_{\rho,\alpha}^*)$ with value zero.  Equivalently,
\begin{equation}\label{eq:optimal-cycle-critical}
J_\alpha(0,\tau^\sharp)
=\eta_{\rho,\alpha}^*D_\rho(\tau^\sharp).
\end{equation}
\end{theorem}

The proof is given in Section~\ref{app:repeated-root}.

\subsection{The auxiliary policy in the monotone regime}
The fixed setup cost can be transformed into a constant term and a shift of the running gain.  Indeed, integration of $e^{-\rho t}$ gives the pointwise identity
\[
-\alpha e^{-\rho\tau}
=-\alpha+\rho\alpha\int_0^\tau e^{-\rho t}\,dt.
\]
Consequently,
\begin{equation}\label{eq:fixed-cost-gain-shift}
A_{\rho,\alpha}(\eta)
=-\alpha+\sup_{\tau\in\mathcal T}
\mathbb E_0\int_0^\tau e^{-\rho t}
\bigl(G(Z_t)-\eta+\rho\alpha\bigr)\,dt.
\end{equation}
The monotone-regime argument therefore applies after replacing $\eta$ by $\eta-\rho\alpha$.

\begin{proposition}\label{prop:repeated-monotone-policy}
Under Assumption~\ref{ass:monotone}, for every $\eta\in\mathbb R$ the process $G(Z_t)-\eta+\rho\alpha$ is nonincreasing.  An optimizer of the stopping problem on the right-hand side of \eqref{eq:fixed-cost-gain-shift} is
\begin{equation}\label{eq:eta-threshold}
\tau_{\alpha,\eta}
:=\inf\{t\ge0:G(Z_t)\le\eta-\rho\alpha\}.
\end{equation}
Moreover,
\begin{equation}\label{eq:monotone-auxiliary-value}
A_{\rho,\alpha}(\eta)
=-\alpha+\mathbb E_0\int_0^{\tau_{\alpha,\eta}}e^{-\rho t}
\bigl(G(Z_t)-\eta+\rho\alpha\bigr)\,dt,
\qquad
\Phi_{\rho,\alpha}(\eta)=A_{\rho,\alpha}(\eta)\vee0.
\end{equation}
\end{proposition}

The proof is given in Section~\ref{app:repeated-policy}.

\subsection{Fixed-cost cycles and the zero-cost limit}
In the monotone regime, without a fixed setup cost, the optimal reward rate equals the gain at the reset state. It is attained by genuine positive-duration cycles: in particular, dispatching no later than the first arrival is optimal. The same rate is also approached by arbitrarily short deterministic cycles. In the same regime, a positive setup cost admits an optimal positive-duration cycle and rules out optimizing sequences of vanishing duration. Moreover, the optimal reward rate is continuous at zero setup cost.

\begin{theorem}[Monotone-regime cycle behavior]\label{thm:monotone-repeated}
Under Assumption~\ref{ass:monotone}, the following assertions hold.
\begin{enumerate}[label=(\roman*),leftmargin=2.5em]
\item For every $\alpha\ge0$ and every cycle with $D_\rho(\tau)>0$,
\begin{equation}\label{eq:monotone-fixed-upper}
\overline J_{\rho,\alpha}(\tau)
\le G(0)-\alpha\frac{q_\rho(\tau)}{D_\rho(\tau)}
=G(0)+\rho\alpha-\frac{\alpha}{D_\rho(\tau)}.
\end{equation}
In particular, $\eta_{\rho,\alpha}^*\le G(0)$.
\item If $\alpha=0$, then
\begin{equation}\label{eq:monotone-average}
\eta_{\rho,0}^*=G(0)=r\mu-c_1.
\end{equation}
The supremum is attained by every cycle rule with $\tau\le T_1$ almost surely and $D_\rho(\tau)>0$, for example $\tau=T_1$ (dispatch at the first arrival), and it is also approached by deterministic cycles $\tau=s$ as $s\downarrow0$.  A positive-duration cycle attains it if and only if $G(Z_t)=G(0)$ for almost every $t\in[0,\tau)$ almost surely.  If $rh(0)<\rho r+c_0$ (equivalently $h(0)<\theta$), this holds if and only if $\tau\le T_1$ almost surely.

\item If $\alpha>0$, deterministic cycles $\tau=s$ satisfy
\begin{equation}\label{eq:short-cycle-fixed-cost}
\overline J_{\rho,\alpha}(s)
=-\frac{\alpha}{s}+O(1)
\longrightarrow-\infty
\qquad\text{as }s\downarrow0.
\end{equation}
More generally, a sequence of cycles with $D_\rho(\tau_m)\to0$ cannot be optimizing, since its discounted averages tend to $-\infty$ by \eqref{eq:monotone-fixed-upper}.
\item The optimal reward rate is continuous at zero setup cost:
\begin{equation}\label{eq:small-fixed-cost-limit}
\eta_{\rho,\alpha}^*\longrightarrow\eta_{\rho,0}^*=G(0)
\qquad\text{as }\alpha\downarrow0.
\end{equation}
\item If $\alpha>0$, an optimal positive-duration cycle exists.  More precisely,
\begin{equation}\label{eq:positive-cost-optimal-cycle}
\tau^\sharp_{\rho,\alpha}
:=\inf\{t\ge0:G(Z_t)\le\eta_{\rho,\alpha}^*-\rho\alpha\}
\end{equation}
satisfies $D_\rho(\tau^\sharp_{\rho,\alpha})>0$ and attains $\eta_{\rho,\alpha}^*$.
\end{enumerate}
\end{theorem}

The proof is given in Section~\ref{app:repeated-cycle}.

\begin{remark}\label{rem:degeneration}
When $\alpha=0$, both dispatching at the first arrival and chattering sequences of vanishingly short deterministic cycles achieve the rate $G(0)$, the latter only in the limit. Both mechanisms rest on the same fact: a costless reset restarts the gain at its maximum $G(0)$, and nothing penalizes frequent resetting.

For a general kernel satisfying Assumption~\ref{ass:kernel}, dispatching at $T_1$ still earns $G(0)$, since the kernel plays no role before the first arrival, but this cycle need not be optimal. Thus $\eta_{\rho,0}^*\ge G(0)$ in general; equality holds in the monotone regime. For example, if $h(0)>\theta$, then the first jump strictly increases the gain, so continuing briefly after $T_1$ earns a rate above $G(0)$. The degenerate Poisson case $h\equiv0$ is excluded by Assumption~\ref{ass:kernel}, which requires $\nu>0$.

The role of a fixed dispatching cost is classical in renewal-reward dispatching models. \textcite{ross1969optimal} considers ongoing Poisson dispatching with any number of dispatches and a fixed cost per dispatch; see also Ross's train-dispatching example \parencite{ross2014introduction}.
These formulations use undiscounted ratios of expected cycle cost to expected cycle length, whereas \eqref{eq:cycle-average} is the discounted-reward analogue.
\end{remark}

\section{Proofs for Section~\ref{sec:problem}}\label{app:problem-proofs}

\subsection{Preliminary results}

\begin{lemma}\label{lem:moments}
Let $\nu_{\rho}:=\int_{0}^{\infty}e^{-\rho t}h(t)\,dt<\nu$.  The mean intensity $m_{z}(t):=\mathbb{E}_{z}\lambda(Z_{t})$ solves the renewal equation
\begin{equation}\label{eq:renewal}
m_{z}(t)=\mu+\pair{h(t+\cdot)}{z} +\int_{0}^{t}h(t-s)m_{z}(s)\,ds,
\end{equation}
and satisfies
\begin{equation}\label{eq:mean-bound}
\sup_{t\ge0}m_{z}(t)\le \bar m(z) :=\frac{\mu+H\,n(z)}{1-\nu},
\qquad \mathbb{E}_{z}n(Z_{t})\le n(z)+t\,\bar m(z).
\end{equation}
Moreover, the Laplace transform of $m_{z}$ satisfies
\begin{equation}\label{eq:laplace-mean}
\int_{0}^{\infty}e^{-\rho t}m_{z}(t)\,dt
\le \frac{\mu/\rho+\nu\,n(z)}{1-\nu_{\rho}},
\end{equation}
and consequently
\begin{equation}\label{eq:discounted-moment}
\sup_{\tau\in\mathcal{T}}
\mathbb{E}_{z}\int_{0}^{\tau}e^{-\rho t}n(Z_{t})\,dt
\le \frac{n(z)}{\rho}
+\frac{\mu/\rho+\nu\,n(z)}{\rho\,(1-\nu_{\rho})}=:\mathcal{C}_{1}(z),
\end{equation}
while \[\sup_{\tau\in\mathcal{T}}\mathbb{E}_{z}[e^{-\rho\tau}n(Z_{\tau})]\le n(z)+\dfrac{\mu/\rho+\nu\,n(z)}{1-\nu_{\rho}}.\]
For $\tau=\infty$, the terminal expression means
$\lim_{t\to\infty}e^{-\rho t}n(Z_t)$, which is shown below to equal zero almost surely; no evaluation at an undefined state $Z_\infty$ is involved.
In addition, the discounted population integral satisfies the second-moment estimate
\begin{equation}\label{eq:discounted-second-moment}
X_z:=\int_0^\infty e^{-\rho t}(1+n(Z_t))\,dt,
\qquad
\mathbb E_z X_z^2\le \mathsf c_\rho(1+n(z)^2),
\end{equation}
where $\mathsf c_\rho<\infty$ depends only on $\rho$, $\mu$, and $\nu$.
Finally, for every $k\ge1$ and $T<\infty$,
\begin{equation}\label{eq:poly-moments}
\mathbb{E}_{z}\Big[\sup_{t\le T}n(Z_{t})^{k}\Big]<\infty.
\end{equation}
\end{lemma}

\begin{proof}
Equation \eqref{eq:lambdaZ} gives
\[
\lambda(Z_t) = \mu+ \langle h(t+\cdot), z\rangle +  \int_0^t h(t-s) \lambda(Z_s)\,ds + \int_0^t h(t-s)\,dM_s.
\]
To take expectations, fix $T<\infty$.  The finite-horizon estimate \eqref{eq:poly-moments}, proved independently below, and $\lambda(Z_s)\le\mu+Hn(Z_s)$ give
\[
\mathbb E_z\int_0^T h(T-s)^2\lambda(Z_s)\,ds
\le H^2T\left(\mu+H\,\mathbb E_z\sup_{s\le T}n(Z_s)\right)<\infty.
\]
Hence the stochastic-convolution martingale is square integrable on $[0,T]$ and has expectation zero; the deterministic convolution term is likewise integrable.  Taking expectations therefore yields the renewal equation \eqref{eq:renewal} for $m_{z}$ on every finite horizon, and hence for every $t\ge0$.

Its solution is $m_{z}=f_{z}+\Upsilon*f_{z}$ with $f_{z}(t)=\mu+\pair{h(t+\cdot)}{z}$ and the resolvent $\Upsilon=\sum_{k\ge1}h^{*k}$, where $\Upsilon$ satisfies
$\int_{0}^{\infty}\Upsilon(t)\,dt=\nu/(1-\nu)$ by \eqref{ass:kernel-sub}.  Since $f_{z}(t)\le\mu+Hn(z)$,
\[
m_{z}(t)\le \big(\mu+Hn(z)\big)\Big(1+\frac{\nu}{1-\nu}\Big)
=\frac{\mu+Hn(z)}{1-\nu}=:\bar m(z),
\]
and $\mathbb{E}_{z}n(Z_{t})=n(z)+\int_{0}^{t}m_{z}(s)\,ds\le n(z)+t\bar m(z)$.

For the discounted bound, apply the same renewal argument with the exponential tilting $e^{-\rho t}$: with $\nu_{\rho}:=\int_{0}^{\infty}e^{-\rho t}h(t)dt$,
\[
\int_{0}^{\infty}e^{-\rho t}m_{z}(t)\,dt
=\frac{\int_{0}^{\infty}e^{-\rho t}f_{z}(t)\,dt}{1-\nu_{\rho}}
\le \frac{\mu/\rho+\nu\,n(z)}{1-\nu_{\rho}},
\]
using
\[
\int_{0}^{\infty}e^{-\rho t}\pair{h(t+\cdot)}{z}\,dt
=\int_{\mathbb R_+}\!\left(\int_{0}^{\infty}e^{-\rho t}h(t+a)\,dt\right)z(da)
\le\nu\,n(z),
\]
since $e^{\rho a}\int_{a}^{\infty}e^{-\rho u}h(u)\,du\le\int_{a}^{\infty}h(u)\,du \le\nu$ for every $a\ge0$.  This is \eqref{eq:laplace-mean}.  Since $t\mapsto n(Z_{t})$ is nondecreasing with $\mathbb{E}_{z}n(Z_{t})=n(z)+\int_{0}^{t}m_{z}(s)\,ds$, Tonelli's theorem gives
\[
\mathbb{E}_{z}\int_{0}^{\tau}e^{-\rho t}n(Z_{t})\,dt
\le\int_{0}^{\infty}e^{-\rho t}\Big(n(z)+\int_{0}^{t}m_{z}(s)\,ds\Big)dt
=\frac{n(z)}{\rho}+\frac{1}{\rho}\int_{0}^{\infty}e^{-\rho s}m_{z}(s)\,ds,
\]
and inserting \eqref{eq:laplace-mean} yields \eqref{eq:discounted-moment}.

Finally, integration by parts for the finite-variation process $e^{-\rho t}n(Z_{t})$, whose only jumps are the $+1$ jumps of $N$, gives
\[
e^{-\rho\tau}n(Z_{\tau})
=n(z)+\int_{0}^{\tau}e^{-\rho t}\,dN_{t}
-\rho\int_{0}^{\tau}e^{-\rho t}n(Z_{t})\,dt
\le n(z)+\int_{0}^{\tau}e^{-\rho t}\,dN_{t}.
\]
By \eqref{eq:intensity-linear-bound} and the finite discounted first moment in \eqref{eq:discounted-moment}, we may compensate the jump integral. Extending the integral to $\mathbb{R}_{+}$ then gives
\[
\mathbb{E}_{z}\big[e^{-\rho\tau}n(Z_{\tau})\big]
\le n(z)+\mathbb{E}_{z}\int_{0}^{\tau}e^{-\rho t}\lambda(Z_{t})\,dt
\le n(z)+\int_{0}^{\infty}e^{-\rho t}m_{z}(t)\,dt
\le n(z)+\frac{\mu/\rho+\nu\,n(z)}{1-\nu_{\rho}},
\]
which proves the terminal-moment bound.

We now verify the convention for $\tau=\infty$.  Both infinite integrals on the right-hand side of the integration-by-parts identity converge almost surely, since their expectations are finite by the estimates above.  Consequently, $e^{-\rho t}n(Z_t)$ has an almost-sure limit $L$ as $t\to\infty$.  On the other hand, \eqref{eq:mean-bound} gives
\[
\mathbb E_z[e^{-\rho t}n(Z_t)]
\le e^{-\rho t}\bigl(n(z)+t\bar m(z)\bigr)\longrightarrow0.
\]
Fatou's lemma therefore yields $\mathbb E_z L=0$, and hence $L=0$ almost surely.  Thus the terminal convention in the lemma statement is justified.

For \eqref{eq:poly-moments}, use the immigration--cluster representation: $n(Z_{t})$ is bounded by $n(z)$ plus the total size of all clusters born from immigrants arriving on $[0,T]$ and from the finitely many initial atoms.  The total size of an immigrant cluster, including its founder, follows a Borel distribution with parameter $\nu<1$ and hence has a finite exponential moment
$\mathbb{E} e^{s_{0}X}<\infty$ for $s_{0}<\nu-1-\log\nu$.  A cluster founded by an initial atom has a first-generation mean of at most $\nu$ and the same descendant law thereafter, so it also has finite exponential moments.  The number of immigrants on $[0,T]$ is Poisson$(\mu T)$; a compound Poisson sum of i.i.d.\ variables with a finite exponential moment has finite moments of all orders, and the finitely many initial clusters only add a finite-moment term.  This proves \eqref{eq:poly-moments}.

For \eqref{eq:discounted-second-moment}, let $S$ be the total size, including the founder, of an immigrant cluster and put $m_j:=\mathbb E S^j$, $j=1,2$.  The exponential-moment property above gives $m_1,m_2<\infty$.  For a cluster founded by an initial atom of age $a$, the first-generation point process has intensity $h(t+a)$; its size is therefore Poisson with mean $\int_a^\infty h(t)\,dt\le\nu$ and can be coupled below a Poisson$(\nu)$ random variable.  All subsequent generations have the same law as in an immigrant cluster, so the total size of this cluster, including the founder, is stochastically dominated by $S$, and its first two moments are bounded by $m_1$ and $m_2$.

Let $S_i$ denote the total size, including the founder, of the cluster founded by initial atom $i$, and let $(T_j,S_j)$ denote the immigrant times and their independent cluster sizes.  Every atom present at time $t$ belongs to one of these clusters, and an atom in an immigrant cluster can contribute only for $t\ge T_j$.  Consequently, with
\[
Q:=\sum_j e^{-\rho T_j}S_j,
\]
we have the pathwise bound
\[
X_z\le \frac1\rho\left(1+\sum_{i=1}^{n(z)}S_i+Q\right).
\]
Campbell's formulas for the marked Poisson immigrant stream give
\[
\mathbb E Q=\mu m_1\int_0^\infty e^{-\rho t}\,dt
=\frac{\mu m_1}{\rho},
\qquad
\mathbb E Q^2
=\mu m_2\int_0^\infty e^{-2\rho t}\,dt+(\mathbb E Q)^2
=\frac{\mu m_2}{2\rho}+\left(\frac{\mu m_1}{\rho}\right)^2.
\]
The initial clusters are mutually independent and independent of $Q$.  Expanding the square in the pathwise bound and using these uniform first- and second-moment bounds yields \eqref{eq:discounted-second-moment}.
\end{proof}

\begin{proof}[Proof of Lemma~\ref{lem:gain-identity}]
Apply integration by parts to $e^{-\rho t}R(Z_{t})$ on $[0,\tau]$: since $n$ is constant between jumps and increases by one at each jump,
\[
e^{-\rho\tau}R(Z_{\tau})
=R(z)+\int_{0}^{\tau}e^{-\rho t}\big(-\rho R(Z_{t})\big)\,dt
+\int_{0}^{\tau}e^{-\rho t}r\,dN_{t}.
\]
Compensation of the jump integral gives
\[
\int_{0}^{\tau}e^{-\rho t}r\,dN_{t}
=\int_{0}^{\tau}e^{-\rho t}r\lambda(Z_{t})\,dt+M_{\tau},
\]
where
\[
M_s:=\int_0^s e^{-\rho t}r\,dN_t
-\int_0^s e^{-\rho t}r\lambda(Z_t)\,dt
\]
is a local martingale.  To justify optional sampling for arbitrary $\tau$, observe that finite-horizon compensation and monotone convergence give
\begin{align*}
\mathbb E_z\int_0^\infty e^{-\rho t}r\,dN_t
&=\mathbb E_z\int_0^\infty e^{-\rho t}r\lambda(Z_t)\,dt\\
&\le r\mathbb E_z\int_0^\infty e^{-\rho t}(\mu+Hn(Z_t))\,dt<\infty
\end{align*}
by \eqref{eq:intensity-linear-bound} and \eqref{eq:discounted-moment}.  Consequently, the expected total variation of $M$ on $\mathbb R_+$ is finite:
\[
\mathbb E_z\int_0^\infty e^{-\rho t}r
\bigl(dN_t+\lambda(Z_t)\,dt\bigr)<\infty.
\]
Thus $M$ is a true, uniformly integrable martingale with an almost-sure and $L^1$ limit $M_\infty$.  Optional sampling therefore applies to every $\tau\in\mathcal T$, including $\tau=\infty$, and gives $\mathbb E_z[M_\tau]=0$.  It follows that
\[
\mathbb{E}_{z}\int_{0}^{\tau}e^{-\rho t}r\,dN_{t}
=\mathbb{E}_{z}\int_{0}^{\tau}e^{-\rho t}r\lambda(Z_{t})\,dt.
\]
Substituting the expression for $e^{-\rho\tau}R(Z_{\tau})$ into the definition of $J(z,\tau)$ in \eqref{eq:objective}, we obtain
\[
J(z,\tau)
=R(z)+\mathbb{E}_{z}\int_{0}^{\tau}e^{-\rho t}
\big(r\lambda(Z_{t})-\rho r n(Z_{t})-c_{0}n(Z_{t})-c_{1}\big)\,dt,
\]
which gives \eqref{eq:gain-identity}.
\end{proof}

\subsection{Proof of the dynamic programming principle}\label{app:dpp}

\begin{proof}[Proof of Theorem~\ref{thm:dpp}]
Fix $z\in\mathcal{M}$ and $\sigma\in\mathcal{T}$. For $\tau\in\mathcal{T}$, on $\{\tau>\sigma\}$ write
\[
\tau=\sigma+\tau_{\sigma},
\]
where $\tau_{\sigma}$ is the remaining stopping time for the process restarted at $(\sigma,Z_{\sigma})$. The strong Markov property \parencite{davis1993markov} gives, on $\{\tau>\sigma\}$,
\begin{align*}
&\mathbb{E}_z\!\left[
e^{-\rho\tau}R(Z_{\tau})
-\int_{\sigma}^{\tau}e^{-\rho t}C(Z_t)\,dt
\,\middle|\,\mathcal{F}_{\sigma}\right]\\
&\qquad=e^{-\rho\sigma}J(Z_{\sigma},\tau_{\sigma})
\le e^{-\rho\sigma}V(Z_{\sigma}).
\end{align*}
Adding the payoff accrued up to $\tau\wedge\sigma$ and noting that the terminal term at $\sigma$ cancels on $\{\tau>\sigma\}$, we obtain
\begin{align*}
J(z,\tau)
&\le \mathbb{E}_z\Big[e^{-\rho(\tau\wedge\sigma)}R(Z_{\tau\wedge\sigma})
-\int_0^{\tau\wedge\sigma}e^{-\rho t}C(Z_t)\,dt\\
&\hspace{35mm}+e^{-\rho\sigma}\big(V(Z_{\sigma})-R(Z_{\sigma})\big)
\mathbf 1_{\{\tau>\sigma\}}\Big].
\end{align*}
Taking the supremum over $\tau$ proves that $V(z)$ is bounded above by the right-hand side of \eqref{eq:dpp}.

For the reverse inequality, fix $\tau\in\mathcal{T}$ and $\varepsilon>0$.  We first make the continuation selection precise.  Work on the canonical c\`adl\`ag path space $\mathbb D$, with shift $(\mathsf S_s\omega)(t)=\omega(s+t)$, and let $\mathfrak S$ be the standard Borel space of stopping rules on $\mathbb D$, parameterized by their adapted distribution functions.  The path payoff associated with a rule $\vartheta\in\mathfrak S$ is measurable, and the discounted moment bounds in Lemma~\ref{lem:moments} make it integrable under every $\mathbb P_\zeta$.  Integration against the Borel Markov kernels $\mathbb P_\zeta$ preserves lower semianalyticity, so $(\zeta,\vartheta)\mapsto-J(\zeta,\vartheta)$ is lower semianalytic \parencite{bertsekas2004stochastic}.  Since its infimum over $\vartheta$ is $-V(\zeta)$, the universally measurable $\varepsilon$-optimal selection theorem \parencite{bertsekas2004stochastic} gives a universally measurable map $\zeta\mapsto\tau^\varepsilon_\zeta\in\mathfrak S$ such that
\begin{equation}\label{eq:dpp-epsilon-selector}
J(\zeta,\tau^\varepsilon_\zeta)\ge V(\zeta)-\varepsilon
\qquad\text{for every }\zeta\in\mathcal M.
\end{equation}

On $A:=\{\tau>\sigma\}$, define the selected remaining rule by
\[
\vartheta_\sigma^\varepsilon(\omega)
:=\tau^\varepsilon_{Z_{\sigma}(\omega)}(\mathsf S_{\sigma(\omega)}\omega),
\]
and concatenate it with the original rule by
\begin{equation}\label{eq:dpp-concatenation}
\widetilde\tau:=\tau\mathbf 1_{A^c}
+\bigl(\sigma+\vartheta_\sigma^\varepsilon\bigr)\mathbf 1_A.
\end{equation}
Here $A\in\mathcal F_\sigma$.  After the usual completion, universal measurability of the selector and measurability of the shift imply that $\vartheta_\sigma^\varepsilon$ is measurable on $A$.  Moreover, for every $t\ge0$,
\[
\{\widetilde\tau\le t\}
=(A^c\cap\{\tau\le t\})
\cup\bigl(A\cap\{\sigma+\vartheta_\sigma^\varepsilon\le t\}\bigr)
\in\mathcal F_t:
\]
the first set is measurable because $\tau$ and $\sigma$ are stopping times, and the second because $A\in\mathcal F_\sigma$ and $\vartheta_\sigma^\varepsilon$ is a stopping rule for the shifted canonical filtration.  Thus \eqref{eq:dpp-concatenation} is admissible.  On $A$, the strong Markov property and \eqref{eq:dpp-epsilon-selector} give a conditional continuation value at least $V(Z_\sigma)-\varepsilon$.  Since $e^{-\rho\sigma}\le1$, the restart calculation therefore gives
\begin{align*}
V(z)\ge J(z,\widetilde\tau)
&\ge \mathbb{E}_z\Big[e^{-\rho(\tau\wedge\sigma)}R(Z_{\tau\wedge\sigma})
-\int_0^{\tau\wedge\sigma}e^{-\rho t}C(Z_t)\,dt\\
&\hspace{35mm}+e^{-\rho\sigma}\big(V(Z_{\sigma})-R(Z_{\sigma})\big)
\mathbf 1_{\{\tau>\sigma\}}\Big]-\varepsilon.
\end{align*}
Taking the supremum over $\tau$ and then letting $\varepsilon\downarrow0$ proves the reverse inequality and hence \eqref{eq:dpp}. Finally, substituting $V=R+W$ and applying the gain identity \eqref{eq:gain-identity} gives the equivalent formulation \eqref{eq:dpp-W}.
\end{proof}

\begin{proof}[Proof of Proposition~\ref{prop:positive-gain}]
Fix $z$ with $G(z)>0$, take the deterministic time $s\in\mathcal{T}$ in \eqref{eq:gain-reduction}, and set
\[
q_s:=\int_0^s e^{-\rho t}\,dt
=\frac{1-e^{-\rho s}}{\rho}=s+O(s^2).
\]
On $\{T_1>s\}$ one has $Z_t=A_t z$ for $t\le s$. Since $t\mapsto G(A_t z)$ is continuous, $G(A_t z)\ge G(z)/2$ on $[0,s]$ for all sufficiently small $s$. For every $t\le s$, the pathwise bound $n(Z_t)\le n(z)+N_s$ also gives
\[
G(Z_t)\ge-(\rho r+c_0)n(Z_t)-c_1\ge-B_s,
\qquad
B_s:=(\rho r+c_0)(n(z)+N_s)+c_1.
\]
Using $0\le e^{-\rho t}\le1$ and decomposing on $\{T_1>s\}$ and $\{T_1\le s\}$ therefore yields
\[
W(z)\ge q_s\left\{\frac{G(z)}2\,\mathbb{P}_z(T_1>s)
-\mathbb{E}_z\!\left[\mathbf 1_{\{T_1\le s\}}B_s\right]\right\}.
\]
By Lemma~\ref{lem:moments},
\[
\mathbb{P}_z(T_1\le s)
\le\mathbb{E}_z\int_0^s\lambda(Z_t)\,dt
\le\bar m(z)s,
\qquad
\mathbb{E}_z N_s\le\bar m(z)s.
\]
Consequently,
\[
\mathbb{E}_z\!\left[\mathbf 1_{\{T_1\le s\}}B_s\right]
\le\big((\rho r+c_0)n(z)+c_1\big)\mathbb{P}_z(T_1\le s)
+(\rho r+c_0)\mathbb{E}_z N_s
=O(s).
\]
Before the first jump, $Z_t=A_t z$, and therefore the survival probability of $T_1$ is
\[
\mathbb P_z(T_1>s)
=\exp\!\left(-\int_0^s\lambda(A_t z)\,dt\right).
\]
Assumption~\ref{ass:kernel-c1} gives
$\lambda(A_t z)=\lambda(z)+O(t)$ uniformly for $t\le s$, so
\[
\mathbb P_z(T_1>s)
=\exp\!\left(-\lambda(z)s+O(s^2)\right)
=1-\lambda(z)s+O(s^2).
\]
It follows that
\[
W(z)\ge q_s\left\{\frac{G(z)}2+O(s)\right\}
=\frac{sG(z)}2+O(s^2),
\]
which is strictly positive for all sufficiently small $s$.
\end{proof}

\subsection{Proof of the verification theorem}\label{app:verification}

Theorem~\ref{thm:verification} is the classical verification theorem for optimal stopping of a piecewise deterministic Markov process (PDMP). We adapt it to the problem associated with the Hawkes age-measure process.

\begin{proof}[Proof of Theorem~\ref{thm:verification}]
Let $v$ be as stated, and choose $\mathsf c_v$ such that $0\le v(\zeta)\le \mathsf c_v(1+n(\zeta))$.  We first construct the integrable dominators used in both localization limits below.  Define
\[
U_z:=n(z)+\int_0^\infty e^{-\rho t}\,dN_t.
\]
Integration by parts for the finite-variation process $e^{-\rho t}n(Z_t)$ gives, for every $s\ge0$,
\begin{equation}\label{eq:verification-terminal-domination}
e^{-\rho s}n(Z_s)
=n(z)+\int_0^s e^{-\rho t}\,dN_t
-\rho\int_0^s e^{-\rho t}n(Z_t)\,dt
\le U_z.
\end{equation}
Moreover, compensation, \eqref{eq:intensity-linear-bound}, and \eqref{eq:discounted-moment} yield
\[
\mathbb E_z U_z
=n(z)+\mathbb E_z\int_0^\infty e^{-\rho t}\lambda(Z_t)\,dt
\le n(z)+\frac{\mu}{\rho}
+H\,\mathbb E_z\int_0^\infty e^{-\rho t}n(Z_t)\,dt<\infty,
\]
so $U_z\in L^1$.  For every stopping time $\vartheta$, \eqref{eq:verification-terminal-domination} therefore gives
\[
0\le e^{-\rho\vartheta}R(Z_\vartheta)\le rU_z,
\qquad
0\le e^{-\rho\vartheta}v(Z_\vartheta)
\le \mathsf c_v+\mathsf c_vU_z,
\]
with the usual zero terminal convention when $\vartheta=\infty$.  Thus all terminal terms below are dominated by the integrable random variable $\mathsf c_v+(\mathsf c_v+r)U_z$.  The running costs satisfy
\[
0\le\int_0^\vartheta e^{-\rho t}C(Z_t)\,dt
\le\mathcal C_z:=\int_0^\infty e^{-\rho t}C(Z_t)\,dt,
\]
and $\mathcal C_z\in L^1$ by \eqref{eq:discounted-moment}.

Although \eqref{eq:dynkin} was stated for cylindrical functions, the assumed flow differentiability supplies the chain rule needed here. Between consecutive jumps, $Z_t=A_{t-T_i}Z_{T_i}$, and hence $(d/dt)v(Z_t)=Dv(Z_t)$; at a jump, $v$ changes by $v(Z_{t-}+\delta_0)-v(Z_{t-})$. Summing the fundamental-theorem-of-calculus identities over the jump-free intervals therefore gives
\[
v(Z_t)=v(z)+\int_0^t Dv(Z_s)\,ds
+\int_0^t\bigl[v(Z_{s-}+\delta_0)-v(Z_{s-})\bigr]\,dN_s.
\]
Compensating the jump integral and localizing, with linear growth of $v$ and the finite-horizon moments from Lemma~\ref{lem:moments}, yields Dynkin's formula for $v$ on bounded localized intervals. Integration by parts for the finite-variation discount factor then extends it to $e^{-\rho t}v(Z_t)$.

For $\tau\in\mathcal{T}$, applying this formula on $[0,\tau\wedge\sigma_{k}]$,
where $\sigma_{k}\uparrow\infty$ is a localizing sequence for the flow regularity
\eqref{eq:verification-regularity}, gives
\[
\mathbb{E}_{z}\big[e^{-\rho(\tau\wedge\sigma_{k})}v(Z_{\tau\wedge\sigma_{k}})\big]
= v(z) + \mathbb{E}_{z}\int_{0}^{\tau\wedge\sigma_{k}}e^{-\rho t}
\big( \mathcal{L} v (Z_{t}) - \rho v (Z_{t}) \big)\,dt.
\]
Using $\mathcal L v\le\rho v+C$ and $v\ge R$, we obtain
\[
v(z)\ge\mathbb{E}_{z}\!\left[
e^{-\rho(\tau\wedge\sigma_{k})}R(Z_{\tau\wedge\sigma_{k}})
-\int_{0}^{\tau\wedge\sigma_{k}}e^{-\rho t}C(Z_{t})\,dt\right].
\]
As $k\to\infty$, right-continuity of the state and continuity of $R$ give pointwise convergence of the terminal terms, while the running-cost integrals converge by monotonicity.  The integrable dominations above therefore justify passage to the limit, yielding $v(z)\ge J(z,\tau)$.  Taking the supremum over $\tau$ gives $v\ge V$.

Next, take $\tau=\tau^{*}=\inf\{t:v(Z_{t})=R(Z_{t})\}$.  On $[0,\tau^{*})$ one has $\rho v-\mathcal L v+C=0$, and hence the same localized Dynkin computation becomes
\[
v(z)=\mathbb E_z\!\left[
e^{-\rho(\tau^*\wedge\sigma_k)}v(Z_{\tau^*\wedge\sigma_k})
-\int_0^{\tau^*\wedge\sigma_k}e^{-\rho t}C(Z_t)\,dt\right].
\]
The same terminal and running-cost dominators permit passage to the limit.  If $\tau^*<\infty$, right-continuity gives $v(Z_{\tau^*})=R(Z_{\tau^*})$; if $\tau^*=\infty$, the discounted terminal term is zero by convention.  Consequently,
\[
v(z)=\mathbb E_z\!\left[e^{-\rho\tau^*}R(Z_{\tau^*})
-\int_0^{\tau^*}e^{-\rho t}C(Z_t)\,dt\right]
=J(z,\tau^*).
\]
Together with $v\ge V$, this proves $v=V$ and optimality of $\tau^*$.
\end{proof}

\subsection{Proof of regularity}\label{app:continuity}

\begin{proof}[Proof of Lemma~\ref{lem:V-regular}]
Fix $N$ and $z,z'\in\mathcal{M}^{(N)}$.  Match their ages as $(a_i)$ and $(a_i')$, and define
\[
\delta_i:=\int_{0}^{\infty}|h(s+a_i)-h(s+a_i')|\,ds,
\qquad \Delta:=\sum_{i=1}^{N}\delta_i.
\]
For $d\ge0$, define the translation modulus
\[
\omega_h(d):=\sup_{0\le s\le d}\|h(\cdot+s)-h\|_{L^1(\mathbb R_+)}.
\]
Then $\delta_i\le\|h(\cdot+|a_i-a_i'|)-h\|_{L^1}\le\omega_h(|a_i-a_i'|)$. Consequently, if the ages are optimally matched and $d_N(z,z')\le d$, then
\begin{equation}\label{eq:uniform-age-discrepancy}
\Delta\le N\omega_h(d),
\end{equation}
uniformly over all ages, including unbounded ones.
Use the immigration--cluster representation with a common Poisson immigrant stream of rate $\mu$ and common descendant kernels.  For each $i$, pair the two founders and couple their child point processes by the common-intensity Poisson coupling.  The expected number of unmatched first-generation births is exactly $\delta_i$.  Pair every common birth, whose birth time and descendant kernel then agree in the two processes, and repeat the construction generation by generation.  Each unmatched birth generates a cluster of expected total size, including itself, at most $(1-\nu)^{-1}$.  Thus the expected total number of unpaired individuals arising from initial atom $i$ is at most $\delta_i/(1-\nu)$.  If $B$ denotes the event that at least one unpaired individual occurs, Markov's inequality gives
\begin{equation}\label{eq:discrepancy-probability}
\mathbb P(B)\le 1\wedge\frac{\Delta}{1-\nu}.
\end{equation}
All baseline immigrants and their descendant clusters are coupled identically. On $B^{c}$, all event times and all ages of noninitial atoms therefore agree in the two processes. The coupling is Markov and compatible with each coordinate: conditionally on the joint history up to time $t$, the future law of $Z$ (respectively $Z'$) depends only on $Z_t$ (respectively $Z'_t$). Thus its compensated counting martingale and one-step stopping value are unchanged in the joint filtration. Stopping times in the enlarged coupled filtration therefore do not raise either coordinate's value beyond $W(z)$ or $W(z')$.

For every stopping time $\tau$ in the common coupled filtration,
\[
\left|\int_{0}^{\tau}e^{-\rho t}G(Z_t)\,dt-
\int_{0}^{\tau}e^{-\rho t}G(Z'_t)\,dt\right|
\le \int_{0}^{\infty}e^{-\rho t}|G(Z_t)-G(Z'_t)|\,dt.
\]
On $B^{c}$, the total masses agree, and the contributions of all noninitial atoms cancel; hence
\[
\int_{0}^{\infty}e^{-\rho t}|G(Z_t)-G(Z'_t)|\,dt
\le r\sum_{i=1}^{N}\int_{0}^{\infty}|h(t+a_i)-h(t+a_i')|\,dt
=r\Delta.
\]
On $B$, the linear growth bound
\[
|G(\zeta)|\le r\mu+c_1+(rH+\rho r+c_0)n(\zeta)
\le c_G(1+n(\zeta))
\]
and the random variables $X_z,X_{z'}$ from \eqref{eq:discounted-second-moment} give
\begin{align*}
&\mathbb E\!\left[\mathbf 1_B\int_0^\infty e^{-\rho t}
\bigl(|G(Z_t)|+|G(Z'_t)|\bigr)\,dt\right]\\
&\qquad\le c_G\,\mathbb E[\mathbf 1_B(X_z+X_{z'})]\\
&\qquad\le c_G\left((\mathbb E X_z^2)^{1/2}
+(\mathbb E X_{z'}^2)^{1/2}\right)\mathbb P(B)^{1/2}
\le \mathsf c_N\mathbb P(B)^{1/2},
\end{align*}
by Cauchy--Schwarz and \eqref{eq:discounted-second-moment}.  Taking suprema over stopping times in \eqref{eq:gain-reduction} therefore yields
\[
|W(z)-W(z')|
\le r\Delta+\mathsf c_N\mathbb P(B)^{1/2}
\le r\Delta+\mathsf c_N\bigl(1\wedge\Delta\bigr)^{1/2},
\]
where \eqref{eq:discrepancy-probability} has been used in the last step and the constant $\mathsf c_N$ may change from line to line.  In particular, for $\Delta\le1$,
\[
|W(z)-W(z')|\le \mathsf c_N\sqrt{\Delta}.
\]
Because $n(z)=n(z')=N$, the same bound holds for $V=W+R$.  Finally, continuity of translations in $L^{1}$ implies $\omega_h(d)\to0$ as $d\downarrow0$. Together with \eqref{eq:uniform-age-discrepancy}, this makes the upper bound a uniform modulus in $d_N(z,z')$ on all of $\mathcal M^{(N)}$, without any bounded-age restriction.  Continuity on the disjoint union of the strata follows.
\end{proof}

\subsection{Viscosity property of the value function}\label{app:viscosity}

Recall that Definition~\ref{def:viscosity} evaluates the jump term at the candidate function.  The derivation below shows that this convention is the correct one: for a test function touching $V$ from one side, the jump bracket of the test function compares with that of $V$ in the right direction, because $\varphi-V$ is extremal at the contact point.

We isolate the short-time content of the dynamic programming principle.

\begin{lemma}[Short-time continuation]\label{lem:short-time}
If $W(z^{*})>0$, that is, $z^*$ is in the continuation region $\mathcal{C}=\{V>R\}$, then waiting for a small deterministic time $s$ is nearly optimal up to $o(s)$ as $s\downarrow0$:
\begin{equation}\label{eq:short-time}
W(z^{*})\le
\mathbb{E}_{z^{*}}\Big[\int_{0}^{s}e^{-\rho t}G(Z_{t})\,dt
+e^{-\rho s}W(Z_{s})\Big]+o(s).
\end{equation}
\end{lemma}

\begin{proof}
Since $W$ is continuous, choose a neighborhood $\mathcal V$ of $z^{*}$ on which $W\ge W(z^{*})/2>0$, and choose $s_0>0$ so that $\mathcal V$ contains the flow segment $\{A_t z^{*}:t\le s_0\}$. Let $\sigma_{\mathcal V}$ be the exit time from $\mathcal V$ and put $\sigma_s:=s\wedge\sigma_{\mathcal V}$. We claim that
\begin{equation}\label{eq:short-time-exit}
W(z^{*})\le\mathbb{E}_{z^{*}}\left[\int_0^{\sigma_s}e^{-\rho t}G(Z_t)\,dt+e^{-\rho\sigma_s}W(Z_{\sigma_s})\right].
\end{equation}
To prove this, let $\tau_\varepsilon$ be $\varepsilon$-optimal for $W(z^*)$, set $A_\varepsilon:=\{\tau_\varepsilon<\sigma_s\}$, and fix $\delta\in(0,W(z^*)/2)$. On $A_\varepsilon$ we have $Z_{\tau_\varepsilon}\in\mathcal V$. Appending a $\delta$-optimal continuation at time $\tau_\varepsilon$ on $A_\varepsilon$, as in \eqref{eq:dpp-concatenation}, therefore increases the value by at least
\[
e^{-\rho s}\left(\frac{W(z^*)}{2}-\delta\right)\mathbb P_{z^*}(A_\varepsilon).
\]
Since $\tau_\varepsilon$ is $\varepsilon$-optimal, this increase is at most $\varepsilon$, and hence $\mathbb P_{z^*}(A_\varepsilon)\to0$ as $\varepsilon\downarrow0$. Next, applying the upper bound in the DPP to $\tau_\varepsilon$ and using $W\ge0$ gives
\[
W(z^*)-\varepsilon\le\mathbb{E}_{z^{*}}\left[\int_0^{\tau_\varepsilon\wedge\sigma_s}e^{-\rho t}G(Z_t)\,dt+e^{-\rho\sigma_s}W(Z_{\sigma_s})\right].
\]
The integrals up to $\tau_\varepsilon\wedge\sigma_s$ and up to $\sigma_s$ differ only on $A_\varepsilon$, and both are dominated by the integrable random variable $\int_0^s e^{-\rho t}|G(Z_t)|\,dt$. Letting $\varepsilon\downarrow0$ proves \eqref{eq:short-time-exit}.

We estimate separately the running-integral and terminal-value differences between \eqref{eq:short-time-exit} and the forced-continuation expression in \eqref{eq:short-time}.  For $s<s_0$, exit before $s$ requires a jump, so $\{\sigma_s<s\}\subseteq\{N_s\ge1\}$. Compensation and the finite local polynomial moments from Lemma~\ref{lem:moments} give the short-time estimates
\begin{equation}\label{eq:short-time-jumps}
\mathbb{P}(N_s\ge1)=O(s),\qquad
\mathbb{E}N_s=O(s),\qquad
\mathbb{E}[N_s(N_s-1)]=O(s^2).
\end{equation}
In particular, $\mathbb{E}N_s^2=O(s)$.

\emph{Running-integral difference.}  This difference vanishes on $\{\sigma_s=s\}$.  On its complement, the linear growth of $G$ and \eqref{eq:short-time-jumps} bound its expected absolute value by
\[
\mathsf c\,\mathbb{E}\!\left[\mathbf 1_{\{N_s\ge1\}}
\int_0^s(1+N_t)\,dt\right]
\le \mathsf c s\,\mathbb{E}\!\left[\mathbf 1_{\{N_s\ge1\}}(1+N_s)\right] =O(s^2).
\]

\emph{Terminal-value difference.}  Write
\[
e^{-\rho\sigma_s}W(Z_{\sigma_s})-e^{-\rho s}W(Z_s)
=e^{-\rho\sigma_s}\big(W(Z_{\sigma_s})-W(Z_s)\big)
+\big(e^{-\rho\sigma_s}-e^{-\rho s}\big)W(Z_s).
\]
The expected absolute value of the discount-factor contribution is $O(s^2)$, again by \eqref{eq:short-time-jumps} and the linear growth of $W$.

On the event that exactly one jump occurs by time $s$, the states $Z_{\sigma_s}$ and $Z_s$ differ only by aging over a period of length at most $s$. For all sufficiently small $s$, both states belong to a fixed compact set in the stratum $\mathcal{M}^{(n(z^{*})+1)}$. Uniform continuity of $W$ on this compact set therefore gives a modulus $\omega$, with $\omega(s)\downarrow0$, such that the expected terminal-state difference on this event is at most $O(s)\omega(s)=o(s)$.

On the event $\{N_s\ge2\}$, linear growth yields
\[
|W(Z_{\sigma_s})|+|W(Z_s)|
\le \mathsf c(1+N_s)\le 2\mathsf c N_s(N_s-1),
\]
so \eqref{eq:short-time-jumps} makes the expected terminal-state difference $O(s^2)$. Combining the two cases shows that the total terminal difference is $o(s)$. The right-hand side of \eqref{eq:short-time-exit} therefore differs from the forced-continuation expression by $o(s)$, which yields \eqref{eq:short-time}.
\end{proof}

\begin{proof}[Proof of Theorem~\ref{thm:viscosity}]
The function $V$ is continuous with at most linear growth by Lemma~\ref{lem:V-regular}, and $V\ge R$ by taking $\tau=0$ in \eqref{eq:objective}.  We use the following short-time expansions at a fixed state $z^*$.  First, Assumption~\ref{ass:kernel-c1} gives
\begin{equation}\label{eq:viscosity-nojump-probability}
p_0(s):=\mathbb P_{z^*}(N_s=0)
=\exp\!\left(-\int_0^s\lambda(A_tz^*)\,dt\right)
=1-s\lambda(z^*)+O(s^2).
\end{equation}
Second, for every continuous function $f$ with at most linear growth,
\begin{equation}\label{eq:viscosity-jump-expansion}
\mathbb E_{z^*}\!\left[\mathbf 1_{\{N_s\ge1\}}e^{-\rho s}f(Z_s)\right]
=s\lambda(z^*)f(z^*+\delta_0)+o(s).
\end{equation}
Indeed, the event $\{N_s=1\}$ has probability $s\lambda(z^*)+O(s^2)$, and on this event the state at time $s$ approaches $z^*+\delta_0$ uniformly as $s\downarrow0$; continuity on the corresponding compact age sets gives the one-jump contribution.  On $\{N_s\ge2\}$, linear growth and \eqref{eq:short-time-jumps} bound the contribution by a constant multiple of $\mathbb E[N_s(N_s-1)]=O(s^2)$.  The same local estimates give
\[
\mathbb E\int_0^s e^{-\rho t}C(Z_t)\,dt=sC(z^*)+o(s),
\qquad
\mathbb E\int_0^s e^{-\rho t}G(Z_t)\,dt=sG(z^*)+o(s).
\]

\emph{Supersolution.}  Let $\varphi$ be cylindrical and touch $V$ from below at $z^*$, so that $\varphi\le V$ and $\varphi(z^*)=V(z^*)$.  Apply the DPP \eqref{eq:dpp} with $\sigma=s$ deterministic and $\tau\equiv\infty$:
\[
V(z^*)\ge
-\mathbb E\int_0^s e^{-\rho t}C(Z_t)\,dt
+\mathbb E\big[e^{-\rho s}V(Z_s)\big].
\]
Decompose the terminal expectation into no-jump and jump events.  On $\{N_s=0\}$, we have $Z_s=A_sz^*$ and $V(A_sz^*)\ge\varphi(A_sz^*)$; on $\{N_s\ge1\}$, retain $V$.  Thus
\[
V(z^*)\ge
-\mathbb E\int_0^s e^{-\rho t}C(Z_t)\,dt
+p_0(s)e^{-\rho s}\varphi(A_sz^*)
+\mathbb E\!\left[\mathbf 1_{\{N_s\ge1\}}e^{-\rho s}V(Z_s)\right].
\]
Since $D\varphi$ is the aging derivative and $\varphi(z^*)=V(z^*)$,
\[
p_0(s)e^{-\rho s}\varphi(A_sz^*)
=V(z^*)+s\bigl(D\varphi(z^*)-\rho V(z^*)-\lambda(z^*)V(z^*)\bigr)+o(s).
\]
Using this display and \eqref{eq:viscosity-jump-expansion} with $f=V$, canceling $V(z^*)$, dividing by $s$, and letting $s\downarrow0$ yields
\[
-C(z^*)+D\varphi(z^*)-\rho V(z^*)
+\lambda(z^*)\bigl[V(z^*+\delta_0)-V(z^*)\bigr] \le 0.
\]
Together with $V\ge R$, this is precisely the supersolution inequality in Definition~\ref{def:viscosity}.

\emph{Subsolution.}  Let $\varphi$ touch $V$ from above at $z^*$, so that $\varphi\ge V$ and $\varphi(z^*)=V(z^*)$.  If $V(z^*)=R(z^*)$, the obstacle entry in the minimum is zero and there is nothing to prove.  Assume therefore that $W(z^*)=V(z^*)-R(z^*)>0$.  By Lemma~\ref{lem:short-time},
\[
W(z^*)\le
\mathbb E\int_0^s e^{-\rho t}G(Z_t)\,dt
+\mathbb E\big[e^{-\rho s}W(Z_s)\big]+o(s).
\]
On $\{N_s=0\}$, use $W(A_sz^*)\le(\varphi-R)(A_sz^*)$; on $\{N_s\ge1\}$, retain $W$.  Since $DR=0$, $R(A_sz^*)=R(z^*)$, and $(\varphi-R)(z^*)=W(z^*)$, the no-jump terminal term expands as
\[
p_0(s)e^{-\rho s}(\varphi-R)(A_sz^*)
=W(z^*)+s\bigl(D\varphi(z^*)-\rho W(z^*)-\lambda(z^*)W(z^*)\bigr)+o(s).
\]
Applying \eqref{eq:viscosity-jump-expansion} with $f=W$ and proceeding as above gives
\[
0\le G(z^*)+D\varphi(z^*)-\rho W(z^*)
+\lambda(z^*)\bigl[W(z^*+\delta_0)-W(z^*)\bigr].
\]
Now $W=V-R$, $R(z^*+\delta_0)-R(z^*)=r$, and
\[
G(z^*)-r\lambda(z^*)+\rho R(z^*)=-C(z^*).
\]
Consequently,
\[
\rho V(z^*)-D\varphi(z^*)
-\lambda(z^*)\bigl[V(z^*+\delta_0)-V(z^*)\bigr]
+C(z^*)\le0,
\]
which is the subsolution inequality in Definition~\ref{def:viscosity}.  This completes the proof.
\end{proof}

\subsection{Proof of the comparison principle}\label{app:comparison}

We use the functions
\[
\Psi(z):=1+n(z)^2,\qquad \Gamma(z):=\int_{\mathbb R_+}a\,z(da),
\qquad p_k(z):=\int_{\mathbb R_+}e^{-ka}\,z(da),\quad k\ge1.
\]
Along the aging flow,
\[
D\Psi=0,\qquad D\Gamma=n,\qquad Dp_k=-kp_k.
\]

The following bounded truncation turns the flow-local test functions below into admissible cylindrical test functions while preserving their global extrema. For $M>0$, define
\[
g_M(a):=
\begin{cases}
a,&0\le a\le M,\\
M+\dfrac{a-M}{1+a-M},&a>M,
\end{cases}
\qquad
\Gamma_M(z):=\int_{\mathbb R_+}g_M(a)\,z(da).
\]
Then $g_M$ is bounded, nondecreasing, and $C^1$ with bounded derivative; moreover, $0\le g_M(a)\le a$, and $g_M(a)\ge M$ whenever $a\ge M$. First locate a global extremizer using the untruncated objective. Quadratic population coercivity bounds $n$ uniformly among all competitors that could improve that extremum. Among such competitors, every term except the $-\sigma\Gamma_M$ terms has a uniform bound, whereas an atom of age at least $M$ contributes at least $\sigma M$ to the penalty. Hence, for $M$ sufficiently large, no state with an atom older than $M$ can improve the extremum. On all remaining states $\Gamma_M=\Gamma$, so replacing $\Gamma$ by $\Gamma_M$ leaves the global extremizer unchanged. A sufficiently short flow segment at the contact point also stays in the region $\{a\le M\}$, and therefore the flow derivative at contact is unchanged. The nonlocal jump term is evaluated using the candidate function itself, rather than the test function, and is unaffected by this truncation.

We first prove that the obstacle constraint is automatic for supersolutions.

\begin{lemma}\label{lem:super-above-R}
Every viscosity supersolution $w$ of \eqref{eq:hjb} with at most linear growth satisfies $w\ge R$ on $\mathcal M$.
\end{lemma}

\begin{proof}
For $\sigma>0$, consider
\[
w(z)-R(z)+\sigma\Psi(z)+\sigma\Gamma(z).
\]
At most linear growth implies that this function tends to $+\infty$ when either $n(z)\to\infty$, or $n(z)$ remains bounded and $\Gamma(z)\to\infty$.  Since its sublevel sets intersect only finitely many strata and have bounded ages on each stratum, lower semicontinuity implies that it attains its minimum at some $z_\sigma\in\mathcal M$.

The function
\[
\varphi(z):=w(z_\sigma) +\bigl(R(z)-R(z_\sigma)\bigr) -\sigma\bigl(\Psi(z)-\Psi(z_\sigma)\bigr) -\sigma\bigl(\Gamma(z)-\Gamma(z_\sigma)\bigr)
\]
touches $w$ from below at $z_\sigma$; after the bounded truncation described above, with $M$ chosen to preserve the global minimum, it is an admissible test function.  If $w(z_\sigma)<R(z_\sigma)$, then the first entry in the supersolution minimum is strictly negative, contradicting the supersolution inequality.
Hence $w(z_\sigma)\ge R(z_\sigma)$.  Minimality therefore gives, for every fixed $z$,
\[
w(z)-R(z)+\sigma\Psi(z)+\sigma\Gamma(z) \ge \sigma\Psi(z_\sigma)+\sigma\Gamma(z_\sigma)\ge0.
\]
Thus $w(z)-R(z)\ge-\sigma(\Psi(z)+\Gamma(z))$, and letting
$\sigma\downarrow0$ proves $w(z)\ge R(z)$.
\end{proof}

\begin{proof}[Proof of Theorem~\ref{thm:comparison}]
We first make a reduction that ensures that the supremum of $u-w$ is
finite.  Put
\[
\nu_\rho:=\int_0^\infty e^{-\rho t}h(t)\,dt,\qquad
g_\rho(a):=\int_0^\infty e^{-\rho t}h(t+a)\,dt,
\]
and define
\[
q(z):=\frac1\rho+\frac{n(z)}\rho
+\frac{\mu/\rho+\langle g_\rho,z\rangle}
{\rho(1-\nu_\rho)}.
\]
Equivalently, by the discounted renewal calculation in
Lemma~\ref{lem:moments},
\[
q(z)=\mathbb E_z\int_0^\infty e^{-\rho t}(1+n(Z_t))\,dt.
\]
In particular, $q$ is continuous, nonnegative, of at most linear growth,
and $q(z)\ge n(z)/\rho$.  Since $g_\rho'=\rho g_\rho-h$, a direct
calculation also gives
\begin{equation}\label{eq:comparison-resolvent}
\rho q-\mathcal Lq=1+n.
\end{equation}
The function $q$ is cylindrical, nonnegative, of at most linear growth, and satisfies $q(z)\ge n(z)/\rho$. We use a superlinear power of $q$, rather than $q$ itself, to coercify the difference. Fix $K\ge1$ and $p\in(1,2)$, and put
\[
Q(z):=(K+q(z))^p.
\]
Since $g_\rho$ and $g_\rho'$ are bounded, $Q$ is an admissible cylindrical function. Taylor's theorem, $1<p<2$, and \eqref{eq:comparison-resolvent} give a constant $\mathsf c_*$, independent of $K$, such that
\begin{equation}\label{eq:comparison-superlinear-resolvent}
\rho Q-\mathcal L Q
\ge (K+q)^{p-1}\bigl[\rho K+p(1+n)-(p-1)\rho q-\mathsf c_*\bigr].
\end{equation}
Indeed, the jump increment of $q$ is a positive constant, so the second-order Taylor remainder at a jump is bounded above by a constant multiple of $(K+q)^{p-2}$. In $\mathcal LQ$ this remainder is multiplied by $\lambda$. Since $K\ge1$ and $q\ge n/\rho$, \eqref{eq:intensity-linear-bound} gives
\[
\frac{\lambda}{K+q}\le\max\{\mu,\rho H\},
\]
so the product is bounded by a constant multiple of $(K+q)^{p-1}$. The definition of $q$ also yields $\rho q\le M_0(1+n)$ for some finite $M_0$. Choose
\[
p-1\le\min\{1/M_0,1/2\},
\qquad K\ge\max\{1,\mathsf c_*/\rho\}.
\]
Then $(p-1)\rho q\le1+n$ and $\rho K\ge\mathsf c_*$, so \eqref{eq:comparison-superlinear-resolvent} implies $\rho Q-\mathcal LQ\ge0$.

For $\varepsilon>0$, $w_\varepsilon:=w+\varepsilon Q$ is again a viscosity supersolution: its obstacle entry is nonnegative, and its HJB entry is the sum of that for $w$ and $\varepsilon(\rho Q-\mathcal LQ)\ge0$. Moreover, $Q(z)\ge(K+n(z)/\rho)^p$, and hence
\[
u(z)-w_\varepsilon(z)
\le \mathsf c(1+n(z))-\varepsilon Q(z)
\longrightarrow-\infty\qquad(n(z)\to\infty).
\]
If we prove $u\le w_\varepsilon$ for every $\varepsilon>0$, letting $\varepsilon\downarrow0$ yields $u\le w$. We therefore replace $w$ by $w_\varepsilon$ in what follows. The rest of the argument uses linear growth of $u$, a linear upper bound on $-w$, and $w\ge R$; these remain available because $Q\ge0$ and the perturbation does not weaken the original lower bound on $w$. Thus we may assume, without loss of generality, that
\[
\varsigma:=\sup_{\mathcal M}(u-w)<+\infty.
\]
Suppose, for contradiction, that $\varsigma>0$.

For $\sigma>0$, define
\[
m_\sigma:=\sup_{z\in\mathcal M}
\left\{u(z)-w(z)-2\sigma\Psi(z)-2\sigma\Gamma(z)\right\}.
\]
The supremum is finite and attained at a finite-age state.  Indeed, the
function being maximized is upper semicontinuous and tends to
$-\infty$ when either the population or the total age tends to infinity.
Furthermore,
\[
m_\sigma\uparrow\varsigma\qquad(\sigma\downarrow0),
\]
so $m_\sigma\ge\varsigma/2>0$ for all sufficiently small $\sigma$.
Fix such a $\sigma$, and set
\[
B_\sigma:=\sup_z
\left\{\mathsf c(1+n(z))-\sigma\Psi(z)-\sigma\Gamma(z)\right\}<\infty .
\]

We now double the variables.  Define
\[
\begin{aligned}
\mathcal D^{0}_{\sigma}(z,z'):={}&u(z)-w(z')
-\sigma\Psi(z)-\sigma\Psi(z')
-\sigma\Gamma(z)-\sigma\Gamma(z').
\end{aligned}
\]
On the set where $\mathcal D^{0}_{\sigma}\ge\varsigma/2$, the population sizes and total ages are bounded
uniformly.  Choose an integer $\mathcal N_\sigma$ bounding these
population sizes, put $K_\sigma:=2B_\sigma+1$, and define
\[
\operatorname{pen}_{\sigma,\eta}(z,z')
:=K_\sigma\bigl(n(z)-n(z')\bigr)^2
+\frac1\eta\sum_{k=1}^{\mathcal N_\sigma}
\bigl(p_k(z)-p_k(z')\bigr)^2 .
\]
This penalty is smooth and cylindrical in each variable.  Its population
part prevents maximizers from lying in different strata, while its age
part detects the difference between two age measures: for measures with
at most $\mathcal N_\sigma$ atoms, equality of the power sums
$p_1,\ldots,p_{\mathcal N_\sigma}$ implies equality of the measures.

Maximize
\[
\mathcal D_{\sigma,\eta}(z,z')
:=\mathcal D^{0}_{\sigma}(z,z')-\operatorname{pen}_{\sigma,\eta}(z,z').
\]
Coercivity and upper semicontinuity give a maximizer
$(\hat z_\eta,\hat z'_\eta)$.  Comparison with diagonal competitors
gives
\[
M_{\sigma,\eta}
:=\mathcal D_{\sigma,\eta}(\hat z_\eta,\hat z'_\eta)
\ge m_\sigma\ge\frac{\varsigma}{2}>0.
\]
If $n(\hat z_\eta)\ne n(\hat z'_\eta)$, then
$\operatorname{pen}_{\sigma,\eta}\ge K_\sigma$, and hence
\[
M_{\sigma,\eta}\le 2B_\sigma-K_\sigma=-1,
\]
a contradiction.  Consequently,
\[
n(\hat z_\eta)=n(\hat z'_\eta)=:\hat N_\eta.
\]
The maximum property also yields
\begin{equation}\label{eq:comparison-power-sum-small}
\sum_{k=1}^{\mathcal N_\sigma}
\bigl(p_k(\hat z_\eta)-p_k(\hat z'_\eta)\bigr)^2
\le \mathsf c_\sigma\eta .
\end{equation}

Under Assumption~\ref{ass:kernel-c1}, $h$ extends continuously to
$[0,\infty]$ by $h(\infty)=0$.  Thus $h(-\log x)$, with value zero
at $x=0$, is uniformly continuous on $[0,1]$.  Together with
\eqref{eq:comparison-power-sum-small} and compactness of finite unions of
compactified population strata, this implies
\begin{equation}\label{eq:comparison-intensity-error}
\bigl|\lambda(\hat z_\eta)-\lambda(\hat z'_\eta)\bigr|
\le\chi_\eta,\qquad \chi_\eta\to0
\quad(\eta\downarrow0).
\end{equation}
Moreover, along a subsequence, both states converge to a common state
$\bar z_\sigma$, which maximizes
$u-w-2\sigma\Psi-2\sigma\Gamma$, and
\[
M_{\sigma,\eta}\longrightarrow m_\sigma.
\]
In particular,
\begin{equation}\label{eq:comparison-weight-vanish}
2\sigma\Psi(\bar z_\sigma)
\le (u-w)(\bar z_\sigma)-m_\sigma
\le \varsigma-m_\sigma.
\end{equation}

Write $\hat z=\hat z_\eta$, $\hat z'=\hat z'_\eta$,
$\hat N=n(\hat z)=n(\hat z')$, and
$\hat d_k=p_k(\hat z)-p_k(\hat z')$.  Freezing one variable at a time in
the maximum property gives a test function $\varphi$ touching $u$
from above at $\hat z$, and a test function $\psi$ touching $w$
from below at $\hat z'$.  Their flow derivatives satisfy
\[
D\varphi(\hat z)
=\sigma\hat N-\frac2\eta
\sum_{k=1}^{\mathcal N_\sigma}k\,p_k(\hat z)\hat d_k,
\]
and
\[
D\psi(\hat z')
=-\sigma\hat N-\frac2\eta
\sum_{k=1}^{\mathcal N_\sigma}k\,p_k(\hat z')\hat d_k.
\]
Therefore
\begin{equation}\label{eq:comparison-flow}
D\varphi(\hat z)-D\psi(\hat z')
=2\sigma\hat N-\frac2\eta
\sum_{k=1}^{\mathcal N_\sigma}k\hat d_k^2
\le2\sigma\hat N.
\end{equation}

If $u(\hat z)\le R(\hat z)$, then
Lemma~\ref{lem:super-above-R} and equality of the two populations imply
\[
u(\hat z)-w(\hat z')
\le R(\hat z)-R(\hat z')=0.
\]
This gives $M_{\sigma,\eta}\le0$, contrary to
$M_{\sigma,\eta}\ge m_\sigma>0$.  Hence $u(\hat z)>R(\hat z)$, so the
HJB branch of the subsolution inequality holds at $\hat z$.  Subtracting
the supersolution inequality at $\hat z'$, and using
$C(\hat z)=C(\hat z')$, yields
\[
\begin{aligned}
\rho\bigl(u(\hat z)-w(\hat z')\bigr)
\le{}&2\sigma\hat N
+\lambda(\hat z')
\left\{
[u(\hat z+\delta_0)-u(\hat z)]
-[w(\hat z'+\delta_0)-w(\hat z')]
\right\}\\
&+\bigl(\lambda(\hat z)-\lambda(\hat z')\bigr)
[u(\hat z+\delta_0)-u(\hat z)] .
\end{aligned}
\]
Here \eqref{eq:comparison-flow} has also been used.

A simultaneous jump at both states leaves $\Gamma$, the population
difference, and every difference $p_k-p_k'$ unchanged.  The maximum
property therefore gives
\[
\begin{aligned}
&[u(\hat z+\delta_0)-u(\hat z)]
-[w(\hat z'+\delta_0)-w(\hat z')]\\
&\qquad\le
\sigma\bigl(\Psi(\hat z+\delta_0)-\Psi(\hat z)\bigr)
+\sigma\bigl(\Psi(\hat z'+\delta_0)-\Psi(\hat z')\bigr)\\
&\qquad=2\sigma(2\hat N+1).
\end{aligned}
\]
At most linear growth also gives
\[
|u(\hat z+\delta_0)-u(\hat z)|\le \mathsf c_\sigma .
\]
Using $\lambda(\hat z')\le\mu+H\hat N$ and
\eqref{eq:comparison-intensity-error}, we can therefore choose a constant
$\mathsf c_{\mathrm a}$, independent of $\sigma$ and $\eta$, such that
\[
\rho\bigl(u(\hat z)-w(\hat z')\bigr)
\le \mathsf c_{\mathrm a}\sigma\bigl(\Psi(\hat z)+\Psi(\hat z')\bigr)
+\mathsf c_\sigma\chi_\eta .
\]
On the other hand, the definition of $M_{\sigma,\eta}$ gives
\[
u(\hat z)-w(\hat z')
\ge M_{\sigma,\eta}
+\sigma\Psi(\hat z)+\sigma\Psi(\hat z')
+\sigma\Gamma(\hat z)+\sigma\Gamma(\hat z').
\]
Combining these estimates, discarding the nonpositive $\Gamma$-terms,
and choosing a sufficiently large constant $\mathsf c_{\mathrm b}$ independent of
$\sigma$ and $\eta$, we obtain
\[
\rho M_{\sigma,\eta}
\le \mathsf c_{\mathrm b}\sigma\bigl(\Psi(\hat z)+\Psi(\hat z')\bigr)
+\mathsf c_\sigma\chi_\eta .
\]
Letting $\eta\downarrow0$ along the selected subsequence and then using
\eqref{eq:comparison-weight-vanish} yields
\[
\rho m_\sigma
\le2\mathsf c_{\mathrm b}\sigma\Psi(\bar z_\sigma)
\le \mathsf c_{\mathrm b}(\varsigma-m_\sigma)
\longrightarrow0
\qquad(\sigma\downarrow0).
\]
This contradicts $m_\sigma\ge\varsigma/2>0$.  Hence $\varsigma\le0$,
which proves $u\le w$ on $\mathcal M$.
\end{proof}

\section{Proofs for Section~\ref{sec:repeated}}\label{app:repeated-proofs}

\subsection{Proof of the one-cycle reduction}\label{app:repeated-reduction}

\begin{proof}[Proof of Theorem~\ref{thm:repeated-reduction}]
We prove the lower and upper bounds in \eqref{eq:repeated-value} separately and then derive the Bellman equation.

\emph{Lower bound.}  Choose cycle rules $\tau^{(m)}$ with $D_\rho(\tau^{(m)})>0$ such that $\overline J_{\rho,\alpha}(\tau^{(m)})\to\eta_{\rho,\alpha}^*$.  For each $m$, independently repeat $\tau^{(m)}$ after every reset and denote the resulting stationary policy by $\mathfrak P_m$.  By \eqref{eq:stationary-cycle-value},
\[
\sup_{\mathfrak P}U_{\rho,\alpha}(\mathfrak P)
\ge U_{\rho,\alpha}(\mathfrak P_m)
=\frac{\overline J_{\rho,\alpha}(\tau^{(m)})}{\rho}.
\]
Letting $m\to\infty$ gives the lower bound in \eqref{eq:repeated-value}.  If a fixed rule attains $\eta_{\rho,\alpha}^*$, the same calculation shows that the infinite-horizon supremum is attained by independently repeating that rule.

\emph{Upper bound.}  Fix an admissible history-dependent policy $\mathfrak P$. We first record a uniform one-cycle integrability bound. For any cycle starting from 0, put
\[
Y(\tau) := \mathbb E_0 \int_0^\tau e^{-\rho t} dN_t =\mathbb{E}_0 \int_0^\tau e^{-\rho t}\lambda(Z_t) dt.
\]
Since $\lambda(Z_t) = \mu+\int_0^t h(t-s)dN_s$ when $Z_0=0$, Fubini's theorem gives
\[
Y(\tau)
\le \mu D_\rho(\tau)
+\mathbb E_0\int_0^\tau e^{-\rho s}
\left(\int_0^\infty e^{-\rho u}h(u)\,du\right)dN_s \le \mu D_\rho(\tau)+\nu_\rho Y(\tau),
\]
where $\nu_\rho=\int_0^\infty e^{-\rho u}h(u)\,du<1$.  Hence $Y(\tau)\le\mu(1-\nu_\rho)^{-1}D_\rho(\tau)$.  Integration by parts for $e^{-\rho t}N_t$ also yields
\[
\mathbb E_0[e^{-\rho\tau}N_\tau]\le Y(\tau),
\qquad \rho\,\mathbb E_0\int_0^\tau e^{-\rho t}N_t\,dt\le Y(\tau).
\]
Consequently, with $K_0:=r\mu/(1-\nu_\rho)+c_0\mu/(\rho(1-\nu_\rho))+c_1$,
\begin{equation}\label{eq:cycle-absolute-bound}
|J_\alpha(0,\tau)| \le K_0D_\rho(\tau)+\alpha q_\rho(\tau),
\end{equation}
and the cycle payoff excluding the setup cost satisfies the same bound without the last term.

Now condition the $k$th cycle on $\mathcal F_{S_{k-1}}$.  Let $J_k$, $D_k$, and $q_k$ denote, respectively, its conditional expected net cycle payoff, discounted duration, and terminal discount factor.  In particular, $J_k$ already includes the fixed-cost term $-\alpha q_k$, and $D_k=(1-q_k)/\rho$.  The definition of $\eta_{\rho,\alpha}^*$ applied to the conditional one-cycle rule gives
\begin{equation}\label{eq:repeated-cycle-bound}
J_k\le\eta_{\rho,\alpha}^*D_k
=\frac{\eta_{\rho,\alpha}^*}{\rho}(1-q_k).
\end{equation}
Moreover, the reset and strong Markov properties yield
\[
\mathbb E\!\left[e^{-\rho S_k}\,\middle|\,\mathcal F_{S_{k-1}}\right]
=e^{-\rho S_{k-1}}q_k.
\]
Multiplying \eqref{eq:repeated-cycle-bound} by $e^{-\rho S_{k-1}}$, taking expectations, and summing over $k=1,\dots,K$ therefore gives
\begin{align*}
\mathbb E\!\left[\sum_{k=1}^{K}e^{-\rho S_{k-1}}J_k\right]
&\le\frac{\eta_{\rho,\alpha}^*}{\rho}
\sum_{k=1}^{K}\mathbb E\!\left[e^{-\rho S_{k-1}}-e^{-\rho S_k}\right]\\
&=\frac{\eta_{\rho,\alpha}^*}{\rho}
\left(1-\mathbb E[e^{-\rho S_K}]\right).
\end{align*}
To pass from $K$ to $\infty$, apply \eqref{eq:cycle-absolute-bound} conditionally to the absolute cycle payoff:
\[
|J_k|\le K_0D_k+\alpha q_k\qquad\text{almost surely}.
\]
Set
\[
Q:=\sum_{k=1}^{\infty}\mathbb E[e^{-\rho S_{k-1}}q_k]
=\sum_{k=1}^{\infty}\mathbb E[e^{-\rho S_k}].
\]
Consequently,
\begin{equation}\label{eq:cycle-absolute-series}
\sum_{k=1}^{\infty}\mathbb E\!\left[e^{-\rho S_{k-1}}|J_k|\right]
\le K_0\sum_{k=1}^{\infty}\mathbb E[e^{-\rho S_{k-1}}D_k]
+\alpha Q.
\end{equation}
The $D_k$-terms are summable after weighting and taking expectations, because
\[
\sum_{k=1}^{\infty}\mathbb E[e^{-\rho S_{k-1}}D_k]=\frac 1\rho\sum_{k=1}^{\infty}\mathbb{E}[e^{-\rho S_{k-1}}-e^{-\rho S_k}]
=\frac{1-\lim_{K\to\infty}\mathbb E[e^{-\rho S_K}]}{\rho}\le\frac 1\rho.
\]
If $\alpha=0$ or $Q<\infty$, these estimates give absolute integrability of the full weighted cycle-payoff series, so its partial sums converge in $L^1$ to $U_{\rho,\alpha}(\mathfrak P)$.  If $\alpha>0$ and $Q=\infty$, the payoffs excluding setup costs are still absolutely summable by the preceding display, whereas the discounted setup-cost series diverges to $-\infty$; thus the policy has value $-\infty$ in the extended sense, and the upper bound is trivial.

Since $S_K\uparrow\infty$ almost surely, bounded convergence gives $\mathbb E[e^{-\rho S_K}]\to0$.  When $\alpha=0$ or $Q<\infty$, the established $L^1$-convergence permits passage to the limit in the finite-$K$ inequality, yielding
\[
U_{\rho,\alpha}(\mathfrak P)\le\frac{\eta_{\rho,\alpha}^*}{\rho}.
\]
When $\alpha>0$ and $Q=\infty$, the policy has value $-\infty$, so the same bound is trivial.  Taking the supremum over $\mathfrak P$ proves the upper bound in \eqref{eq:repeated-value}.

\emph{Reset Bellman equation.}  Put $U_{\rho,\alpha}^*=\eta_{\rho,\alpha}^*/\rho$.  For every cycle with $D_\rho(\tau)>0$,
\begin{align*}
J_\alpha(0,\tau)+q_\rho(\tau)U_{\rho,\alpha}^*
-U_{\rho,\alpha}^*
&=J_\alpha(0,\tau)-\eta_{\rho,\alpha}^*D_\rho(\tau)\\
&=\frac{1-q_\rho(\tau)}{\rho}
\bigl(\overline J_{\rho,\alpha}(\tau)-\eta_{\rho,\alpha}^*\bigr)
\le0.
\end{align*}
Thus $U_{\rho,\alpha}^*$ is an upper bound for every one-cycle value on the right-hand side of \eqref{eq:reset-bellman}.  Conversely, along the sequence $\tau^{(m)}$ chosen above, $\overline J_{\rho,\alpha}(\tau^{(m)})\to\eta_{\rho,\alpha}^*$ and $0\le1-q_\rho(\tau^{(m)})\le1$, so the displayed expression tends to zero.  This proves \eqref{eq:reset-bellman}.
\end{proof}

\subsection{Proof of the root characterization}\label{app:repeated-root}

\begin{proof}[Proof of Theorem~\ref{thm:repeated-root}]
For each fixed $\tau$, the map
\[
\eta\mapsto J_\alpha(0,\tau)-\eta D_\rho(\tau)
\]
is affine and nonincreasing.  Thus $A_{\rho,\alpha}$ is the pointwise supremum of affine nonincreasing functions and is therefore convex and nonincreasing.  Taking the maximum with the zero function preserves both properties.  Moreover, $0\le D_\rho(\tau)\le1/\rho$, so for every $\eta_1,\eta_2$ and every $\tau$,
\[
J_\alpha(0,\tau)-\eta_1D_\rho(\tau)
\le J_\alpha(0,\tau)-\eta_2D_\rho(\tau)
+\frac{|\eta_1-\eta_2|}{\rho}.
\]
Taking suprema and interchanging $\eta_1$ and $\eta_2$ shows that $A_{\rho,\alpha}$ is $1/\rho$-Lipschitz; the maximum with zero has the same Lipschitz constant.

If $\eta<\eta_{\rho,\alpha}^*$, there is a cycle with positive discounted duration and $\overline J_{\rho,\alpha}(\tau)>\eta$, and hence
\[
J_\alpha(0,\tau)-\eta D_\rho(\tau)>0.
\]
Therefore $\Phi_{\rho,\alpha}(\eta)>0$.  If $\eta\ge\eta_{\rho,\alpha}^*$, every cycle with positive discounted duration satisfies
\[
J_\alpha(0,\tau)-\eta D_\rho(\tau)
=D_\rho(\tau)
\bigl(\overline J_{\rho,\alpha}(\tau)-\eta\bigr)\le0.
\]
The only cycle with $D_\rho(\tau)=0$ is $\tau=0$ almost surely, whose auxiliary value is $-\alpha\le0$.  Hence $A_{\rho,\alpha}(\eta)\le0$ and $\Phi_{\rho,\alpha}(\eta)=0$.  This proves \eqref{eq:root-sign} and \eqref{eq:root-characterization}.

Finally, at $\eta=\eta_{\rho,\alpha}^*$, choose cycles $\tau^{(m)}$ with $D_\rho(\tau^{(m)})>0$ and $\overline J_{\rho,\alpha}(\tau^{(m)})\to\eta_{\rho,\alpha}^*$.  Since $0<D_\rho(\tau^{(m)})\le1/\rho$,
\[
J_\alpha(0,\tau^{(m)})-\eta_{\rho,\alpha}^*D_\rho(\tau^{(m)})
=D_\rho(\tau^{(m)})\bigl(\overline J_{\rho,\alpha}(\tau^{(m)})-\eta_{\rho,\alpha}^*\bigr)
\longrightarrow0.
\]
Together with $A_{\rho,\alpha}(\eta_{\rho,\alpha}^*)\le0$, this gives $A_{\rho,\alpha}(\eta_{\rho,\alpha}^*)=0$, independently of whether the supremum is attained.  If there exists a cycle $\tau^\sharp$ with $D_\rho(\tau^\sharp)>0$ attaining this zero supremum, then its zero auxiliary value is equivalent to \eqref{eq:optimal-cycle-critical}, and division by $D_\rho(\tau^\sharp)$ gives $\overline J_{\rho,\alpha}(\tau^\sharp)=\eta_{\rho,\alpha}^*$.  If no such zero-attaining cycle exists, no positive-duration cycle attains the supremum; no existence assertion is being made.
\end{proof}

\subsection{Proof of the auxiliary threshold policy}\label{app:repeated-policy}

\begin{proof}[Proof of Proposition~\ref{prop:repeated-monotone-policy}]
Write $\widetilde G_t:=G(Z_t)-\eta+\rho\alpha$ and, for $\sigma\in\mathcal T$,
\[
I(\sigma):=\int_0^\sigma e^{-\rho t}\widetilde G_t\,dt.
\]
Lemma~\ref{lem:gain-monotone} and right-continuity imply that $\widetilde G$ is nonincreasing, strictly positive before $\tau_{\alpha,\eta}$, and nonpositive at and after $\tau_{\alpha,\eta}$.  If $\sigma\le\tau_{\alpha,\eta}$, then
\[
I(\tau_{\alpha,\eta})-I(\sigma)
=\int_\sigma^{\tau_{\alpha,\eta}}e^{-\rho t}\widetilde G_t\,dt\ge0;
\]
 if $\sigma>\tau_{\alpha,\eta}$, then
\[
I(\sigma)-I(\tau_{\alpha,\eta})
=\int_{\tau_{\alpha,\eta}}^\sigma e^{-\rho t}\widetilde G_t\,dt\le0.
\]
Thus $I(\sigma)\le I(\tau_{\alpha,\eta})$ pathwise in either case.  In particular, when $\tau_{\alpha,\eta}=0$, monotonicity gives $\widetilde G_t\le\widetilde G_0\le0$ for every $t\ge0$, so $I(\sigma)\le0=I(0)$ and immediate stopping is optimal.  The discounted one-cycle moment bounds justify the same inequalities for infinite stopping times and permit taking expectations.  This proves optimality in \eqref{eq:fixed-cost-gain-shift}, and \eqref{eq:monotone-auxiliary-value} follows by substitution.
\end{proof}

\subsection{Proof of monotone-regime cycle behavior}\label{app:repeated-cycle}

\begin{proof}[Proof of Theorem~\ref{thm:monotone-repeated}]
Pathwise monotonicity gives $G(Z_t)\le G(0)$, and hence
\begin{equation}\label{eq:zero-cost-cycle-loss}
G(0)D_\rho(\tau)-J(0,\tau)
=\mathbb E_0\int_0^\tau e^{-\rho t}
\bigl(G(0)-G(Z_t)\bigr)\,dt\ge0.
\end{equation}
Therefore $\overline J_{\rho,0}(\tau)\le G(0)$.  Since $J_\alpha(0,\tau)=J(0,\tau)-\alpha q_\rho(\tau)$, division by $D_\rho(\tau)$ gives
\[
\overline J_{\rho,\alpha}(\tau)
=\overline J_{\rho,0}(\tau)
-\alpha\frac{q_\rho(\tau)}{D_\rho(\tau)}
\le G(0)-\alpha\frac{q_\rho(\tau)}{D_\rho(\tau)}.
\]
The identity $q_\rho(\tau)=1-\rho D_\rho(\tau)$ yields the equality in \eqref{eq:monotone-fixed-upper} and proves part (i).

For part (ii), it remains to show that the zero-cost upper bound is approached by short deterministic cycles.  On $\{N_s=0\}$, the process remains at the reset state throughout $[0,s]$, so $G(Z_t)=G(0)$ there.  Thus
\[
J(0,s)-G(0)D_\rho(s)
=\mathbb E_0\!\left[\mathbf 1_{\{N_s\ge1\}}
\int_0^s e^{-\rho t}\bigl(G(Z_t)-G(0)\bigr)\,dt\right].
\]
The linear growth of $G$ gives $|G(Z_t)-G(0)|\le \mathsf c(1+N_s)$ for $t\le s$, and therefore
\[
|J(0,s)-G(0)D_\rho(s)|
\le \mathsf c s\,\mathbb E_0\!\left[\mathbf 1_{\{N_s\ge1\}}(1+N_s)\right]
=O(s^2),
\]
where $\mathbb P_0(N_s\ge1)=O(s)$ and $\mathbb E_0N_s=O(s)$ follow from the local intensity bounds.  Since $D_\rho(s)=s+O(s^2)$, division yields
\begin{equation}\label{eq:zero-cost-short-cycle-rate}
\overline J_{\rho,0}(s)=G(0)+O(s)
\longrightarrow G(0)
\qquad\text{as }s\downarrow0.
\end{equation}
The equality condition follows from \eqref{eq:zero-cost-cycle-loss}: equality holds precisely when its nonnegative integrand vanishes almost everywhere before clearing, almost surely.  Since $Z_t=A_t0=0$ for $t<T_1$, we have $G(Z_t)=G(0)$ on $[0,T_1)$, so every rule with $\tau\le T_1$ and $D_\rho(\tau)>0$ attains $G(0)$.  For $\tau=T_1$, which is exponential with rate $\mu$ under $\mathbb P_0$, one computes directly $D_\rho(T_1)=1/(\mu+\rho)$ and $J(0,T_1)=G(0)/(\mu+\rho)$.  Conversely, if $h(0)<\theta$, then after the first arrival, $G(Z_t)\le G(0)+rh(t-T_1)-(\rho r+c_0)<G(0)$ for all $t\ge T_1$ by the monotone-regime computation, so equality in \eqref{eq:zero-cost-cycle-loss} forces $\tau\le T_1$ almost surely.

For part (iii), \eqref{eq:zero-cost-short-cycle-rate} and $D_\rho(s)=s+O(s^2)$ give
\[
\overline J_{\rho,\alpha}(s)
=\overline J_{\rho,0}(s)
-\alpha\frac{e^{-\rho s}}{D_\rho(s)}
=-\frac{\alpha}{s}+O(1).
\]
If $D_\rho(\tau_m)\to0$, then $q_\rho(\tau_m)/D_\rho(\tau_m)=1/D_\rho(\tau_m)-\rho\to\infty$, so \eqref{eq:monotone-fixed-upper} forces $\overline J_{\rho,\alpha}(\tau_m)\to-\infty$.  Since any fixed positive-duration deterministic cycle has a finite discounted average, such a sequence cannot approach $\eta_{\rho,\alpha}^*$.

For part (iv), fix $s>0$.  Then
\[
\liminf_{\alpha\downarrow0}\eta_{\rho,\alpha}^*
\ge\lim_{\alpha\downarrow0}\overline J_{\rho,\alpha}(s)
=\overline J_{\rho,0}(s).
\]
Letting $s\downarrow0$ and using \eqref{eq:zero-cost-short-cycle-rate} gives $\liminf_{\alpha\downarrow0}\eta_{\rho,\alpha}^*\ge G(0)$.  Part (i) supplies the reverse upper bound, which proves \eqref{eq:small-fixed-cost-limit}.

For part (v), let $\tau^\sharp_{\rho,\alpha}$ be as in \eqref{eq:positive-cost-optimal-cycle}. Since $\eta_{\rho,\alpha}^*\le G(0)$ by part (i) and $\alpha>0$, before the first arrival we have
\[
G(Z_t)=G(0)>\eta_{\rho,\alpha}^*-\rho\alpha,
\qquad t<T_1.
\]
Thus $\tau^\sharp_{\rho,\alpha}\ge T_1>0$, and in particular $D_\rho(\tau^\sharp_{\rho,\alpha})>0$. Proposition~\ref{prop:repeated-monotone-policy}, with $\eta=\eta_{\rho,\alpha}^*$, shows that $\tau^\sharp_{\rho,\alpha}$ attains the supremum in $A_{\rho,\alpha}(\eta_{\rho,\alpha}^*)$. The proof of Theorem~\ref{thm:repeated-root} gives $A_{\rho,\alpha}(\eta_{\rho,\alpha}^*)=0$. The optimality criterion in that theorem therefore implies that $\tau^\sharp_{\rho,\alpha}$ is an optimal cycle.
\end{proof}

\section{Conclusion}\label{sec:conclusion}

This paper identifies two structural principles governing optimal dispatching of self-exciting event streams: effective gain and reset friction.  The effective-gain transformation reduces a terminal-reward stopping problem to the harvesting of a running reward and provides a common basis for dynamic programming, verification, and a unique viscosity characterization on the space of counting measures.  When the gain is pathwise nonincreasing, the same principle yields an exact affine dispatching rule: continue precisely when current arrival momentum exceeds the cost-adjusted burden of the accumulated population.  Exponential kernels reduce this rule to a two-dimensional count--intensity problem with an explicit jump-free hitting time and an almost surely finite optimal dispatch time.

For repeated dispatching, the one-cycle reduction and scalar root condition characterize the optimal discounted-average reward even under history-dependent cycle rules. They also expose the economic role of reset friction. In the monotone regime, with costless resetting, the optimal rate is the instantaneous post-reset gain, which is attained by dispatching at the first arrival and approached by vanishingly short cycles. A positive setup cost suppresses the short-cycle mechanism, while the optimal reward rate remains continuous as that cost vanishes. In the same regime, the auxiliary threshold policy evaluated at the optimal rate attains the zero auxiliary value and therefore supplies an optimal positive-duration cycle for every positive setup cost.

Several extensions follow naturally. Outside the monotone regime, a nonpositive current gain need not make stopping optimal, since subsequent excitation may restore the profitability of continuation; characterizing the resulting stopping regions remains open. More generally, the effective-gain representation and the measure-valued viscosity framework developed here provide a basis for studying richer reset mechanisms, state-dependent dispatch costs, and computational approximations for kernels whose gain is not pathwise monotone. 

A particularly direct extension concerns marked Hawkes processes. Suppose that each event time $T_i$ carries a mark $\xi_i$ taking values in a mark space $\mathcal{X}$, and that
\[
\lambda_t=\mu+\sum_{T_i<t}h(t-T_i,\xi_i),
\]
where each $\xi_i$ is independent of $\mathcal F_{T_i-}$ and has a common given distribution on $\mathcal X$. The age-measure state can then be augmented to a counting measure on $\mathbb{R}_{+}\times\mathcal{X}$, with each event contributing an atom $\delta_{(0,\xi_i)}$ and subsequent aging acting on the first coordinate. This construction retains the piecewise deterministic Markov structure. The generator and the associated verification and comparison arguments would additionally involve integration over the mark distribution, while explicit pathwise threshold conditions would require suitable control of the mark-dependent jump increments. Marks could also enter the terminal reward or running costs, allowing the value of a dispatch to depend on the composition as well as the size of the accumulated population.

Further extensions include nonlinear Hawkes intensities, multivariate mutually exciting event streams, state-dependent baseline intensities, and models allowing inhibitory effects. The compensation argument underlying the gain identity remains a useful starting point under appropriate stability and moment conditions.

\printbibliography

\end{document}